\documentclass[10pt,a4paper]{article}
\usepackage[T1]{fontenc}
\usepackage{helvet}

\usepackage{geometry}
\usepackage{}
\usepackage{amsmath}
\usepackage{amssymb}
\usepackage{amsthm}
\usepackage{bbm}
\usepackage{mathtools}
\usepackage{stmaryrd}
\usepackage[all]{xy}
\usepackage{hyperref}
\usepackage{graphicx}
\usepackage[utf8]{inputenc}
\usepackage{blindtext}
\usepackage[document]{ragged2e}
\usepackage{subcaption}
\usepackage{placeins}
\usepackage[main=english]{babel}
\usepackage{enumitem}
\usepackage{float}
\usepackage{tikz}
\usetikzlibrary{calc}
\usetikzlibrary{patterns}
\usepackage{comment}
\usepackage{multirow}
\usepackage{hhline}
\usepackage{pdfpages}
\usepackage{cleveref}
\usepackage{wrapfig}
\usepackage{lscape}
\usepackage{rotating}
\usepackage{textcomp}

\numberwithin{equation}{section}

\usepackage[
backend=bibtex,
autocite=inline,
autolang=hyphen,
autopunct,
style=numeric,
sorting=nty,
giveninits=true,
doi=false,
url=true,
isbn=false,
maxcitenames=50,
maxbibnames = 50,
]{biblatex}
\AtEveryBibitem{\clearfield{note}} 
\AtEveryBibitem{\clearfield{volume}}
\AtEveryBibitem{\clearfield{number}}  
\renewbibmacro{in:}{%
  \ifentrytype{article}{}{\printtext{\bibstring{in}\intitlepunct}}}

\newtheorem{theorem}{Theorem}[section]

\newtheorem{lemma}[theorem]{Lemma}
\newtheorem{remark}[theorem]{Remark}

\newtheorem{proposition}[theorem]{Proposition}

\makeatletter
\def\moverlay{\mathpalette\mov@rlay}
\def\mov@rlay#1#2{\leavevmode\vtop{%
   \baselineskip\z@skip \lineskiplimit-\maxdimen
   \ialign{\hfil$\m@th#1##$\hfil\cr#2\crcr}}}
\newcommand{\charfusion}[3][\mathord]{
    #1{\ifx#1\mathop\vphantom{#2}\fi
        \mathpalette\mov@rlay{#2\cr#3}
      }
    \ifx#1\mathop\expandafter\displaylimits\fi}
\makeatother

\newcommand{\CR}{\operatorname{CR}}
\newcommand{\vertiii}[1]{{\left\vert\kern-0.25ex\left\vert\kern-0.25ex\left\vert #1 
    \right\vert\kern-0.25ex\right\vert\kern-0.25ex\right\vert}}
\newcommand{\range}[1]{{\mathbb{N}_{\leq #1}}}
\newcommand{\multirange}[2]{{\mathbb{N}_{\leq #2}^{#1}}}
\newcommand{\llbrace}{\{ \! \! \{}
\newcommand{\rrbrace}{\} \!\! \}}

\def\XXint#1#2#3{{\setbox0=\hbox{$#1{#2#3}{\int}$ }
\vcenter{\hbox{$#2#3$ }}\kern-.6\wd0}}

\title{Properties of orthogonal projections into high-order Crouzeix-Raviart finite element spaces}
\author{Bohne, Nis-Erik\footnote{nis-erik.bohne@math.uzh.ch, Universität Zürich, Institut für Mathematik, Winterthurerstrasse 190, CH-8057 Zürich}}
\date{17. Dezember 2026}

\begin{document}

\maketitle
\justifying

\begin{abstract}
This paper investigates both the $H^1$ and $L^2$ orthogonal projections into Crouzeix--Raviart finite element spaces of odd degree $k \geq 3$. We prove that the degree of freedom induced quasi-interpolation operator into high-order Crouzeix--Raviart finite element spaces of odd degree $k \geq 3$ does not constitute the $H^1$ orthogonal projection as it is the case for the lowest order Crouzeix-Raviart finite element space. 
Furthermore, we show that the $H^1$ orthogonal projection is in general a globally supported Crouzeix--Raviart function.
Additionally, we prove that the $L^2$ orthogonal projection of a locally supported source function decays exponentially away from the support of the source. This theoretical exponential decay result is supported with numerical experiments.
\end{abstract}

 \textbf{MSC-Classification:} 65N30


\section{Introduction}

In the optimality analysis of the non-conforming lowest order Crouzeix--Raviart adaptive finite element method for the Poisson model problem in $2d$, the orthogonal projection with respect to the energy bilinear form, $a_{\mathcal{T}} ( u, v) = \sum_{K \in \mathcal{T}} \int_K \langle \nabla u , \nabla v \rangle$, plays a vital role. Through element wise integration by parts, one shows that the degree of freedom induced quasi-interpolation operator $I_{1,0}^{\mathcal{T}, \CR} : H_0^1 ( \Omega ) + \CR_{1,0} ( \mathcal{T} ) \to \CR_{1,0} ( \mathcal{T} )$ constitutes the orthogonal projection with respect to the aforementioned energy bilinear form, also referred to as the $H^1$ orthogonal projection throughout this paper. This has major implications. First, the $H^1$ orthogonal projection into the lowest order Crouzeix--Raviart finite element space only considers local quantities, namely the integral mean over edges. As a consequence, the $H^1$ orthogonal projection localizes around the support of the source function. Second, having an explicit description of the orthogonal projection with respect to the energy bilinear form allows one to obtain further orthogonality properties under mesh-refinement. Both of these properties are exploited when following the sufficient framework of proof for optimal rates of adaptive finite elements presented in \cite{CFPP-AxiomsOfAdaptivity}, colloquially known as the axioms of adaptivity. In \cite{BMS-NCAFEMOptimal} and \cite{Rabus-OptimalRatesNCFEM}, the explicit knowledge of the $H^1$ orthogonal projection leads to quasi-orthogonality under mesh refinement of the finite element solutions and thus to R-linear convergence of the adaptive algorithm, see \cite[Prop. 4.10]{CFPP-AxiomsOfAdaptivity}. In \cite{CarstensenPuttkammer-howToProofDiscreteReliabiltiyNonConf}, the orthogonal projections with respect to the energy bilinear form is a key component in the proof of discrete reliability of two finite element solutions under mesh-refinement.

This localization of the orthogonal projection into the lowest order Crouzeix--Raviart finite element space is not limited to the $H^1$ orthogonal projection but also applies to the $L^2$ projection. It is easy to prove that in $2d$, the lowest order Crouzeix--Raviart basis functions are biorthogonal with respect to the $L^2$ scalar product, see e.g., \cite[(6.3)]{DST21-SobolevLPStabilityL2} for the case $d=2$. The $L^2$ orthogonal projection plays an important role in the analysis of parabolic problems, see e.g., \cite{EJ-AdaptiveFEMParabolic95}. In \cite{TV-L2qasiOptimalityParabolic}, equivalence between the $H^1$ stability of the $L^2$ orthogonal projection and optimal numerical schemes for parabolic problems is established. A key ingredient in the $H^1$ stability of the $L^2$ projection into finite element spaces are exponential decay estimates of the $L^2$ projection away from the support of the source function, cf. e.g., \cite{BY14-H1StabL2} for the conforming Lagrange finite elements. 

For high-order Crouzeix--Raviart finite element methods of odd degree $k \geq 3$, the connection of the degree of freedom induced quasi-interpolation operator $I_{k,0}^{\mathcal{T}, \CR} : H_0^1 ( \Omega ) + \CR_{k,0} ( \mathcal{T} ) \to \CR_{k,0} ( \mathcal{T} )$ and the $H^1$ orthogonal projection into $\CR_{k,0} ( \mathcal{T} )$ is unclear. In \cite{BS26-dRelCR}, the use of the $H^1$ orthogonal projection is circumvented by the construction and usage of novel quasi-interpolation operators. Furthermore, we do not expect the same localization of the $L^2$ orthogonal projection into the high-order Crouzeix--Raviart finite element methods of odd degree as in the lowest order case. However we expect to recover the exponential decay away from the support of function, as the conforming high order Lagrange finite elements are contained in the high-order Crouzeix--Raviart finite element spaces.

In this article, we prove that the equivalence between degree of freedom induced quasi-interpolation operator $I_{k,0}^{\mathcal{T}, \CR}$ and the orthogonal projection with respect to the energy bilinear form for the Poisson model problem does not hold. We show that $I_{k,0}^{ \mathcal{T}, \CR}$ \textbf{cannot} be the $H^1$ orthogonal projection, by construction a counter example. The same locally supported counter example is used to prove that the orthogonal projection into the Crouzeix--Raviart finite element space of degree $k = 3$ is a globally supported Crouzeix--Raviart function, indicating that the high-order orthogonal projection into the Crouzeix--Raviart finite element space is in general a global operator. Additionally, we show that the exponential decay of $L^2$ orthogonal projection also holds for high-order Crouzeix--Raviart finite element spaces of odd degree $k \geq 3$.

This paper is organized as follows: In Section \ref{Sec:Notation}, we introduce the notation on meshes and function spaces used throughout the article. Section \ref{Sec:H1Ortho} investigates the connection between the degree of freedom induced quasi-interpolation operator $I_{k,0}^{\mathcal{T},\CR}$ for odd $k \geq 3$ and the $H^1$ orthogonal projection. Section \ref{Sec:L2Orhto} discusses exponential decay estimates of the $L^2$ orthogonal projection of locally supported source functions and Section \ref{Sec:NumericalExperiments} underpins the theoretical decay estimates with numerical experiments. While Section \ref{Sec:H1Ortho} consists of first principal calculations, Section \ref{Sec:L2Orhto} closely follows the approaches of \cite[Sec. 2]{BY14-H1StabL2} and \cite[Sec. 2]{DST21-SobolevLPStabilityL2}.

\section{Notation}
\label{Sec:Notation}

For $n \in \mathbb{N}_0$ we define the index sets $\range{n} := \{0, 1, \dots , n \}$ and $\multirange{2}{n} := \{  \boldsymbol{\alpha} \in \mathbb{N}_0^2 
\; \vert \; 0 \leq
\vert \boldsymbol{\alpha} \vert := \sum_{i=1}^2 \alpha_i  \leq n \}$. Assume that $(L, (\cdot, \cdot) )$ is a Hilbert space such that the subspace $H \subseteq L$ with an bilinear form $a: H \times H \to \mathbb{R}$ forms a Hilbert space. Then for a finite dimensional subspace $S \subseteq L$, $\Pi_S^H : H \to S$ denotes the orthogonal projection form $H$ onto $S$ with respect to the bilinear form $a$, i.e.
\begin{align}
a (u - \Pi_S^H u , v_S ) 
&= 
0
\qquad \forall v_S \in S.
\label{Eq:Notation orthogonal projection}
\end{align}
It is clear that the subspace $S$ must be compatible with the bilinear form $a$. If $S$ consists of local polynomials of degree $k \geq 1$, we add the polynomial degree for clarification, i.e., $\Pi_{S,k}^H$ if needed.

\subsection{Mesh related notation}
Let $\Omega \subseteq \mathbb{R}^2$ be some fixed bounded polygonal Lipschitz domain with boundary $\partial \Omega$ and let $\mathcal{T}$ be an admissible triangulation of the domain $\Omega$ into closed triangles. We say $\mathcal{T}$ is admissible if the intersection $K \cap K^{\prime}$ of any two distinct triangles $K, K^{\prime}\in \mathcal{T}$ is either empty, a common edge or a common vertex. For any triangle $K \in \mathcal{T}$, we denote the set of its edges by $\mathcal{E} ( K )$, the set of vertices by $\mathcal{V} ( K )$ and we write $\mathbf{n}_{\partial K} : \partial K \to \mathbb{R}^2$ for the unit normal vector pointing out of $K$. We denote the volume of $K$ by $\vert K \vert > 0$. 

The set of all edges and vertices, $\mathcal{E} ( \mathcal{T} )$ and $\mathcal{V} ( \mathcal{T} )$ are simply the union of all triangle edges/vertices. i.e.,
$
\mathcal{E} ( \mathcal{T} )
:= 
\bigcup_{K \in \mathcal{T}} \mathcal{E} ( K )
$
and
$
\mathcal{V} ( \mathcal{T} )
:= 
\bigcup_{K \in \mathcal{T}} \mathcal{V} ( K )
$.
To specify the location of the edges/vertices, we use subscripts. More specifically, we write $\mathcal{E}_{\partial \Omega } ( \mathcal{T} ) := \{E \in \mathcal{E} ( \mathcal{T} ) \; \vert \; E \subseteq \partial \Omega \}$ for the boundary edges and $\mathcal{E}_{\Omega } ( \mathcal{T}) := \mathcal{E} (\mathcal{T} ) \setminus \mathcal{E}_{\partial \Omega} ( \mathcal{T} )$ for interior edges. The same notation convention applies to $\mathcal{V} ( \mathcal{T} )$ and the local sets $\mathcal{E} ( K ), \ \mathcal{V} ( K )$.
For any edge $E \in \mathcal{E} ( \mathcal{T} )$, let $\mathcal{T}_E := \{K \in \mathcal{E} ( \mathcal{T} ) \; \vert \; E \subseteq \partial K \}$ be the edge patch and let $\mathbf{n}_E$ be a fixed unit normal vector to $E$, with the convention that $\mathbf{n}_E$ points into the unbounded exterior of $\Omega$ if $E \in \mathcal{E}_{\partial \Omega} ( \mathcal{T} ) $. This choice of edge normal vector induces a labeling of the edge patch of the form $\mathcal{T}_E = \{K_+, K_{-}\}$, such that $\mathbf{n}_{ \partial K_{\pm}} \vert_E = \pm \mathbf{n}_E$. For the length of $E$, we write $\vert E \vert > 0$. 
Finally, let $T \subset \mathbb{R}^2$ be the reference element, given by $T := \operatorname{conv} \{ \mathbf{Z}_0, \mathbf{Z}_1, \mathbf{Z}_2 \}$, where $\mathbf{Z}_0 := \mathbf{0} \in \mathbb{R}^2$ is the origin, $ \mathbf{Z}_1 :=\mathbf{e}_i \in \mathbb{R}^2$ is the $i$-th Cartesian unit vector for $i \in \{1,2\}$ and $\operatorname{conv} ( \omega ) \subseteq \mathbb{R}^2$ denotes the convex hull of some set $\omega \subseteq \mathbb{R}^2$.
To further distinguish the reference element $T$ from any other triangle $K \in \mathcal{T}$, we enumerate $\mathcal{E} ( T ) = \{ F_0, F_1, F_2 \}$ with $F_i$ being the edge opposite $\mathbf{Z}_i$ for $i \in \{0,1,2\}$. See Figure \ref{Fig:Triangulation globality} for reference.

\subsection{Functions and function spaces}
Standard Sobolev notation applies. $L^2 ( \Omega )$ denotes the space of square integrable functions equipped with scalar product $(u,v)_{L^2 ( \Omega)} := \int_{\Omega} uv$ and norm $\Vert u \Vert_{L^2 ( \Omega )} := (u,u)_{L^2 ( \Omega )}^{1/2}$ for any $u,v \in L^2 ( \Omega )$. For vector valued square integrable functions we write $\mathbf{L}^2 (\Omega )$ and let the $\mathbf{L}^2$ scalar product and -norm be given by
$( \mathbf{u},\mathbf{v})_{\mathbf{L}^2 ( \Omega )} 
:= 
{\int_{\Omega} \langle \mathbf{u}, \mathbf{v} \rangle}$
and
$\Vert \mathbf{u} \Vert_{\mathbf{L}^2 ( \Omega )}
:=
( \mathbf{u}, \mathbf{u})_{\mathbf{L}^2 ( \Omega )}$
for all $\mathbf{u}, \mathbf{v} \in \mathbf{L}^2 ( \Omega )$,
where $\langle \cdot, \cdot \rangle$ denotes the euclidean scalar product in $\mathbb{R}^2$.
The space of weakly differentiable $L^2$ functions is denoted by $H^1 ( \Omega )$ and we write $\nabla u \in \mathbf{L}^2 ( \Omega )$ for the gradient of $u \in H^1 ( \Omega )$. The $H^1$ (semi-)norm $\vert u \vert_{H^1 ( \Omega )}$ and $\Vert u \Vert_{H^1 ( \Omega )}$ for $u \in H^1 ( \Omega )$ are given by
$ \vert u \vert_{H^1 ( \Omega )}
:= 
\Vert \nabla u \Vert_{\mathbf{L}^2 ( \Omega )}
$
and
$\Vert \mathbf{u} \Vert_{H^1 ( \Omega )}
:=
(\Vert u \Vert_{L^2 ( \Omega )}^2 + \vert u \vert_{H^1 ( \Omega )}^2 )^{1/2}$.
The closure with respect to the $H^1$ norm of compactly supported $C^{\infty}$ functions is denoted by $H_0^1 ( \Omega )$. 
The space of piecewise $H^1$ functions reads $H^1 ( \mathcal{T} ) := \{ u \in L^2 ( \Omega ) \; \vert \; \forall K \in \mathcal{T}: \ u \vert_{\operatorname{int} (K)} \in H^1 ( \operatorname{int} (K) ) \}$ and the piecewise gradient $\nabla_{\mathcal{T}} u \in \mathbf{L}^2 ( \Omega )$ is given by $( \nabla_{\mathcal{T}} u) \vert_{\operatorname{int} (K)} = \nabla ( u \vert_{\operatorname{int} (K)})$ for every $K \in \mathcal{T}$, with $\operatorname{int} (K)$ denoting the interior of $K$. 
A function $u \in H^1 ( \mathcal{T} )$ may be discontinuous over interior edges $E \in \mathcal{E}_{\Omega} ( \mathcal{T} )$ and thus the values on interior edges is not uniquely defined. For $K \in \mathcal{T}$ the function $u \vert_{\operatorname{int} (K)}$ is well defined and the restriction $ u \vert_K$ equals $u \vert_{\operatorname{int} (K)}$ and is defined on the boundary $\partial K$ of $K$ as the continuous extension to $\partial K$. Similarly, the sum of two function $u,v \in H^1 (\mathcal{T})$ on $K$ is defined by $(u+v) \vert_K := u \vert_K + v \vert_K$. This definition coincides with the standard restriction to $K$ for continuous functions $u,v \in C^0 ( \overline{\Omega})$. Furthermore, we define the jump/average of $u \in H^1 ( \mathcal{T} )$ over $E \in \mathcal{E}$ by $\llbracket u \rrbracket_E : = u \vert_{K_+} \vert_E
-  u \vert_{K_-} \vert_E$ and 
$\llbrace u \rrbrace_E :=
(  u \vert_{K_+} \vert_E 
+ 
 u \vert_{K_-} \vert_E )/2
$ 
for all inner edges $E \in \mathcal{E}_{\Omega} ( \mathcal{T} )$,
utilizing the induced labeling of $\mathcal{T}_E$ from the previous paragraph. For boundary edges, both the jump and average over an edge is simply its restriction to said edge.
We denote the space of bivariate polynomials of degree at most $n \in \mathbb{N}_0$ over $\omega \subseteq \mathbb{R}^2$ by $\mathbb{P}_n ( \omega )$ with the convention that $\mathbb{P}_{-1} ( \omega ) = \{ 0 \}$ and we set the space of piecewise polynomials of degree $k$ as $\mathbb{P}_k ( \mathcal{T} ) 
:=
\{ p \in H^1 ( \mathcal{T} ) \; \vert \; \forall K \in \mathcal{T}: \ p \vert_K \in \mathbb{P}_k (K) \}$.
With this notation and definition of the jump over edges, we define the non-conforming approximation spaces $H_k^{\CR} ( \mathcal{T}), H_{k,0}^{\CR} ( \mathcal{T} ) \subseteq H^1 ( \mathcal{T} )$ a well as the high-order Crouzeix--Raviart finite element spaces. Hence, given polynomial degree $k \in \mathbb{N}$ let
\begin{subequations} \label{Eq:Broken H1 jumps}
\begin{align}
H_k^{\CR} ( \mathcal{T} )
&:=
\{ u \in H^1 ( \mathcal{T} ) 
\; \vert \;
\forall E \in \mathcal{E}_{\Omega} ( \mathcal{T} ) : \
\llbracket u \rrbracket_E \perp_{L^2 (E)} \mathbb{P}_{k-1} ( E ) \},
\label{SubEq:Broken H1 jumps - full}
\\
H_{k,0}^{\CR} ( \mathcal{T} )
&:=
\{ u \in H_k^{\CR} ( \mathcal{T} ) 
\; \vert \;
\forall E \in \mathcal{E}_{ \partial \Omega} ( \mathcal{T} ) : \
\left. u \right\vert_E 
 \perp_{L^2 (E)} \mathbb{P}_{k-1} ( E ) \},
\end{align}
\end{subequations}
as well as their discrete counter parts
\begin{subequations} \label{Eq:Polyspaces}
\begin{align}
\CR_k ( \mathcal{T} )
&:=
\{ u \in \mathbb{P}_k ( \mathcal{T} ) 
\; \vert \;
\forall E \in \mathcal{E}_{\Omega} ( \mathcal{T} ) : \
\llbracket u \rrbracket_E \perp_{L^2 (E)} \mathbb{P}_{k-1} ( E ) \}
=
H_k^{\CR} ( \mathcal{T} ) \cap \mathbb{P}_k ( \mathcal{T} ),
\label{SubEq:Polyspaces - CRk}
\\
\CR_{k,0} ( \mathcal{T} )
&:=
\{ u \in \CR_k ( \mathcal{T} ) 
\; \vert \;
\forall E \in \mathcal{E}_{ \partial \Omega} ( \mathcal{T} ) : \
\left. u \right\vert_E 
 \perp_{L^2 (E)} \mathbb{P}_{k-1} ( E ) \}
=
H_{k,0}^{\CR} ( \mathcal{T} ) \cap \mathbb{P}_k ( \mathcal{T} ).
\label{SubEq:Polyspaces - CRk0}
\end{align}
\end{subequations}
Similarly, we write $S_k ( \mathcal{T} ) := \mathbb{P}_k ( \mathcal{T} ) \cap H^1 ( \Omega )$ and $S_{k,0} ( \mathcal{T}) := \mathbb{P}_k ( \mathcal{T} ) \cap H_0^1 ( \Omega )$ for the Lagrange finite element spaces.

An important tool in this paper are the bivariate Jacobi type orthogonal polynomials first proposed in  \cite{Proriol_ortho}.
Given any $K \in \mathcal{T}$ let $\lambda_{K,\mathbf{z}} \in \mathbb{P}_1 ( K )$ be the barycentric coordinates characterized by $\lambda_{K,\mathbf{z}} ( \mathbf{y}) = \delta_{\mathbf{z}, \mathbf{y} }$ for all $\mathbf{z},\mathbf{y} \in \mathcal{V} ( K )$. Here $\delta_{\mathbf{z}, \mathbf{y} }$ denotes the Kronecker delta. Further we write $\varphi_{\mathbf{z}} \in S_1 ( \mathcal{T} )$, characterized by $\varphi_{\mathbf{z}} ( \mathbf{y} ) = \delta_{\mathbf{z}, \mathbf{y} }$ for all $\mathbf{z} , \mathbf{y} \in \mathcal{V} ( \mathcal{T} )$. Clearly $\varphi_{\mathbf{z}} \vert_K = \lambda_{K,\mathbf{z}}$ for all $K \in \mathcal{T}$ with $\mathbf{z} \in \mathcal{V} ( K )$.
We enumerate $\mathcal{V}( K )$ counter clockwise and denote by $E_i \in \mathcal{E} ( K )$ the edge opposite $\mathbf{z}_i$ in $K$ for $i \in \{0,1,2\}$. For parameters $\alpha, \beta, \gamma > -1$ and $\mathbf{m} \in \mathbb{N}_0^2$, set $P_{K, \mathbf{m}}^{(\alpha, \beta, \gamma)} \in S_{\vert \mathbf{m} \vert} ( \mathcal{T} )$ as
\begin{align}
P_{K,\mathbf{m}}^{(\alpha, \beta, \gamma)} 
&:=
P_{m_1}^{(\alpha ,2 m_2 + \beta + \gamma + 1)} ( 1 - 2 \varphi_{\mathbf{z}_1})
( \varphi_{\mathbf{z}_0} + \varphi_{\mathbf{z}_2})^{m_2}
P_{m_2}^{(\beta, \gamma)} 
\left( 2 \frac{\varphi_{\mathbf{z}_2}}{\varphi_{\mathbf{z}_0} + \varphi_{\mathbf{z}_2}} - 1 \right),
\label{Eq:Bivariate ortho poly}
\end{align}
where $P_m^{(\alpha, \beta)} \in \mathbb{P}_n ( [-1,1] )$ are the Jacobi-Polynomials of degree $m \in \mathbb{N}_0$ for parameters $\alpha, \beta > -1$ (cf., \cite[Table 18.3.1]{NIST:DLMF}). Via affine pullbacks, support properties of the weight function and the orthogonality properties of the Jacobi polynomials one computes that
\begin{align}
\left( W_K^{( \alpha, \beta, \gamma)} 
P_{K, \mathbf{m}}^{( \alpha, \beta, \gamma)}, 
P_{K^{\prime}, \mathbf{m}^{\prime}}^{( \alpha, \beta, \gamma)} \right)_{L^2 ( \Omega )}
&= 
C_{\mathbf{m}}^{(\alpha,\beta,\gamma)}
\frac{\vert K \vert}{\vert T \vert} 
\delta_{K, K^{\prime}}
\delta_{\mathbf{m},\mathbf{m}^{\prime}}
\qquad
\forall
K, K^{\prime} \in \mathcal{T}, \
\mathbf{m}, \mathbf{m}^{\prime} \in \mathbb{N}_0^2,
\label{Eq:Bivariate orthogonality}
\end{align}
where $W_K^{(\alpha,\beta,\gamma)} = \varphi_{\mathbf{z}_0}^{\gamma} \varphi_{\mathbf{z}_1}^{\alpha} \varphi_{\mathbf{z}_2}^{\beta}$, and $C_{\mathbf{m}}^{(\alpha, \beta, \gamma)} > 0$ solely depends on $\mathbf{m}$ and the parameters $\alpha, \beta, \gamma > -1$. Note that $W_K^{(\alpha,\beta,\gamma)}$ and $P_{K,\mathbf{m}}^{(\alpha, \beta, \gamma)}$ implicitly depend on the parametrization of $K$. 

\section{Non-locality of the piecewise $H^1$ orthogonal projection onto high order $\CR_k$ spaces for odd $k \geq 3$}
\label{Sec:H1Ortho}

For any odd polynomial degree $k \geq 1$, the degrees of freedom (dofs) of the Crouzeix-Raviart finite element space induce a \textquotedblleft natural\textquotedblright \ quasi-interpolation operator characterized in the following proposition.

\begin{proposition}[see. e.g., {\cite[Lem. 2.1]{ArnoldBrezzi-mixedNonConvFEM85},\cite[Lem. 3.3]{BS26-dRelCR}}] \label{Prop:Quasi-Interpolation}
For any odd polynomial degree $k \geq 1$, the quasi-interpolation operator $I_{k,0}^{\mathcal{T},\CR} : H_{k,0}^{\CR} ( \mathcal{T} ) \to \CR_{k,0} ( \mathcal{T} )$ is implicitly and uniquely defined via the following property: given $u \in H_{k,0}^{\CR} ( \mathcal{T} )$, then $I_{k,0}^{\mathcal{T},\CR} u$ satisfies
\begin{align}
\begin{matrix}
( u - I_{k,0}^{\mathcal{T},\CR} u, q )_{L^2 ( E )}
=
0
& \text{and} &
( u - I_{k,0}^{\mathcal{T},\CR} u, p )_{L^2 ( K )}
=
0
\end{matrix}
\label{Eq:Def quasi-interpolation}
\end{align}
for every $q \in \mathbb{P}_{k-1} ( E )$, $E \in \mathcal{E}_{\Omega} ( \mathcal{T} )$, $p \in \mathbb{P}_{k-3} (K)$ and $K \in \mathcal{T}$.
\end{proposition}

For the choice $k=1$, \eqref{Eq:Def quasi-interpolation} reduces to $(u - I_{k,0}^{\mathcal{T},\CR}u,1)_{L^2 (E)} = 0$ for every $E \in \mathcal{E}_{\Omega} ( \mathcal{T})$. It is a well-known fact, that this zero-integral-mean condition over every edge and an application of triangle wise integration by parts reveals
\begin{align}
a_{\mathcal{T}} ( u - I_{1,0}^{\mathcal{T}, \CR} u , v_{\CR} ) 
&=
0
\qquad
\forall v_{\CR} \in \CR_{1,0} ( \mathcal{T} ),
\label{Eq:Lowest order orthogonality}
\end{align}
where the bilinear form $a_{\mathcal{T}} : H_{k,0}^{\CR} ( \mathcal{T} ) \times H_{k,0}^{\CR} ( \mathcal{T} ) \to \mathbb{R}$ is given by $a_{\mathcal{T}} (u,v) := (\nabla_{\mathcal{T}} u, \nabla_{\mathcal{T}} v)_{\mathbf{L}^2 ( \Omega )}$. Since the discrete Friedrichs inequality \cite[Thm 5.3]{Vohralik-DiscretePoincare} implies that $\Vert \nabla_{\mathcal{T}} \cdot \Vert_{\mathbf{L}^2( \Omega )} = a_{\mathcal{T}} ( \cdot, \cdot)^{1/2}$ is a norm on $H_{k,0}^{\CR} ( \mathcal{T} )$, \eqref{Eq:Lowest order orthogonality} implies that $I_{1,0}^{\mathcal{T}, \CR}$ constitutes the orthogonal projection with respect to the scalar product $a_{\mathcal{T} }$. This fact is heavily used in the proofs of optimal convergence of the lowest order adaptive Crouzeix--Raviart finite element method for the Poisson model problem, see, e.g.,  \cite{BMS-NCAFEMOptimal, CarstensenPuttkammer-howToProofDiscreteReliabiltiyNonConf,Rabus-OptimalRatesNCFEM} for its use. As mentioned in \cite[Sec. 1]{BS26-dRelCR}, we do not expect \eqref{Eq:Lowest order orthogonality} to hold for general odd $k \geq 3$.
This section provides two results regarding the piecewise $H^1$ orthogonal projection onto arbitrary high order Crouzeix--Raviart finite element spaces. Both of them are proven via counter example. 

First, we show that \eqref{Eq:Lowest order orthogonality} \textbf{does not} hold for the quasi-interpolation operator $I_{k,0}^{\mathcal{T},\CR} :  H_{k,0}^{\CR} ( \mathcal{T} ) \to \CR_{k,0} ( \mathcal{T} )$ from Proposition \ref{Prop:Quasi-Interpolation} for any odd $k \geq 3$ and thus proving that $I_{k,0}^{\mathcal{T},\CR}$ \textbf{cannot} be the orthogonal projection with respect to $a_{\mathcal{T}}$. See Theorem \ref{Thm:Main1} for reference. 

Second, we prove for $k=3$ that the true orthogonal projection $\Pi_{\CR,3}^{H^1} :  H_{3,0}^{\CR} ( \mathcal{T} ) \to \CR_{3,0} ( \mathcal{T} )$ with respect to $a_{\mathcal{T}}$ is global. For this we consider a simple fixed mesh $\mathcal{T}_0$ as seen in Figure \ref{Fig:Triangulation globality} and the counter example $u_{K_0} \in H_0^1 ( \Omega )$, computed in the proof of Theorem \ref{Thm:Main1}, supported on $K_0 \in \mathcal{T}_0$. We then prove that $ \operatorname{supp} ( \Pi_{\CR,3}^{H^1} ) = \overline{\Omega}$.


\subsection{Quasi-interpolation via degrees of freedom}
\label{SubSeq:Dof Interpolation}

We now prove that the degree of freedom induced quasi-interpolation operator from Proposition \ref{Prop:Quasi-Interpolation} is \textbf{not} the $H^1$ orthogonal projection onto $\CR_{k,0} ( \mathcal{T} )$ for all odd $k \geq 3$.
We start, by stating the main theorem of this section.

\begin{theorem} \label{Thm:Main1}
For every odd $k \geq 3$, there exists a trial function $u \in H_0^1 (\Omega)$ and a test function $v_{\CR} \in \CR_{k,0} ( \mathcal{T} )$ such that $a_{\mathcal{T}} ( u - I_{k,0}^{\mathcal{T},\CR} u , v_{\CR} ) \neq 0$, where $I_{k,0}^{\mathcal{T},\CR} :  H_{k,0}^{\CR} ( \mathcal{T} ) \to \CR_{k,0} ( \mathcal{T} )$ is as in Proposition \ref{Prop:Quasi-Interpolation}.
\end{theorem}

\begin{proof}[Proof of Theorem \ref{Thm:Main1}]
\emph{Step1: Construction of the trial function $u \in H_0^1 ( \Omega )$.}
Let $K \in \mathcal{T}$ be any triangle and enumerate $\mathcal{V} (K)$ counter clock wise in such a way that the edge $E_1 \in \mathcal{E} ( K )$ opposite vertex $\mathbf{z}_1$ is an inner edge, i.e., $E_1 \in \mathcal{E}_{\Omega} ( \mathcal{T} )$. For $\boldsymbol{\alpha} := (k-2,0)$, we define $u_K \in H_0^1 ( \Omega )$ by
\begin{align}
u_K 
&:= 
W_K^{(1,1,1)} P_{K, \boldsymbol{\alpha}}^{(1,1,1)}
\label{Eq:Def Counter example}
\end{align}
where $P_{K, \boldsymbol{\alpha}}^{(1,1,1)}$ is as in \eqref{Eq:Bivariate ortho poly}.
By construction, we have that $u_K \in S_{k+1} ( \mathcal{T} )  \subseteq H_0^1 ( \Omega )$ with $\operatorname{supp} u_K = K$. Hence $(u_K, q)_{L^2 (E) } = 0$ for all $E \in \mathcal{E} ( \mathcal{T} )$ and $q \in \mathbb{P}_{k-1} ( E )$.
We further observe, that the function $u_K$ is an instance of \cite[(4.2c)]{BS26-dRelCR} for the above defined choice of $\boldsymbol{\alpha}$ and $K$. Since $\vert \boldsymbol{\alpha} \vert = k-2$ we invoke \cite[Prop. 4.2 (4.6c)]{BS26-dRelCR} and conclude that $(u_K, p )_{L^2 ( K )} = 0$ for all $K \in \mathcal{T}$ and $p \in \mathbb{P}_{k-3} ( K )$. Therefore Proposition \ref{Prop:Quasi-Interpolation} implies that $I_{k,0}^{\mathcal{T},\CR} u_K = 0$.

\emph{Step 2: Construction of the test function $v_{\CR} \in \CR_{k,0} ( \mathcal{T} )$.}
As $E_1 \in \mathcal{E}_{\Omega} ( K )$ by definition, we set $v_{\CR} := b_{E_1,k-1} \in \CR_{k,0} ( \mathcal{T} )$ (cf., \cite[(4.2a)]{BS26-dRelCR}) and observe that
$
v_{\CR} \vert_K 
 =
P_k^{(0,0)} ( 1 - 2 \lambda_{K,\mathbf{z}_1})
$. 
The support property of $u_K \in H_0^1 ( \Omega )$ and integration by parts reveals
\begin{align*}
a_{\mathcal{T}} ( u_K, v_{\CR})
&=
( \nabla ( W_K^{(1,1,1)} P_{K,\alpha}^{(1,1,1)} ), 
\nabla v_{\CR} )_{\mathbf{L}^2 ( K )}
=
-(W_K^{(1,1,1)} P_{K,\boldsymbol{\alpha}}^{(1,1,1)}, \Delta v_{\CR} )_{L^2 ( K )}.
\end{align*}
Applying \cite[18.9.15]{NIST:DLMF} twice, we get $\operatorname{d}^2 / \operatorname{d} x^2 P_k^{(0,0)} (x) 
= (k+1)(k+2) P_{k-2}^{(2,2)} (x) /4$ and hence, some basic calculations yield
$
\Delta ( v_{\CR} \vert_K ) 
= 
(k+1)(k+2)
 \Vert \nabla \lambda_{K,\mathbf{z}_1} \Vert^2 
P_k^{(2,2)} ( 1-2 \lambda_{K,\mathbf{z}_1})
$. Here $\Vert  \nabla \lambda_{K,\mathbf{z}_1} \Vert$ is the standard euclidean norm of the constant vector field $\nabla \lambda_{K,\mathbf{z}_1}$.
Recall that $\boldsymbol{\alpha} = (k-2,0)$ and plugging this into \eqref{Eq:Bivariate ortho poly} shows that $P_{K,\boldsymbol{\alpha}}^{(1,1,1)} = P_{k-2}^{(1,3)} ( 1 - 2 \lambda_{K,\mathbf{z}_1})$. This and an affine pullback to the reference element $T$ implies
\begin{align*}
a_{\mathcal{K} } (u_T, v_{\CR} )
&=
-(k+1)(k+2)
\Vert \nabla \lambda_{K,\mathbf{z}_1} \Vert^2 
(W_K P_{k-2}^{(1,3)} ( 1 -2 \lambda_{T,\mathbf{z}_1} ), P_{k-2}^{(2,2)} (1 -2 \lambda_{T,\mathbf{z}_1} ) )_{L^2 ( T )} 
\\
&=
C_{K,k}
\int_{0}^{1}
\int_{0}^{1-x}
xy(1-x-y)
P_{k-2}^{(1,3)} ( 1-2x )
P_{k-2}^{(2,2)} (1-2 x )
\operatorname{d}y
\end{align*}
where $C_{K,k} = -(k+1)(k+2) \Vert \nabla \lambda_{K,\mathbf{z}_1} \Vert \vert K \vert / \vert T \vert < 0$. Two further changes of variables with some rearranging of terms computes
\begin{align*}
\int_{0}^{1}
\int_{0}^{1-x}
xy(1-x-y)
P_{k-2}^{(1,3)} ( 1-2x )
P_{k-2}^{(2,2)} (1-2 x )
\operatorname{d}y
\operatorname{d}x
& 
=
\frac{1}{6 \cdot 2^5}
\int_{-1}^1
(1-t)(1+t)^3
P_{k-2}^{(1,3)} ( t )
P_{k-2}^{(2,2)} ( t )
\operatorname{d}t.
\end{align*}
Through the relation \cite[18.9.5]{BS26-dRelCR} an the orthogonality of $P_{k-2}^{(1,3)}$ with respect to the weight function $t \mapsto (1-t)(1+t)^3$ on the interval $[-1,1]$,
\begin{align*}
\int_{-1}^1
(1-t)(1+t)^3
P_{k-2}^{(1,3)} ( t )
P_{k-2}^{(2,2)} ( t )
\operatorname{d}t
&=
\frac{k+3}{2k + 1}
\int_{-1}^1
(1-t)(1+t)^3
P_{k-2}^{(1,3)} ( t )
P_{k-2}^{(2,3)} ( t )
\operatorname{d}t
\end{align*}
follows.
An application of \cite[7.392(8.)]{GradshteynRyzhik-Table-8th} for the choices $\alpha = 1$, $\beta = 3$ and $ \varrho = 2$ reveals 
\begin{align*}
\int_{-1}^1
(1-t)(1+t)^3
P_{k-2}^{(1,3)} ( t )
P_{k-2}^{(2,3)} ( t )
\operatorname{d}t
&=
\frac{2^5 (k-1)!  ( k+1 )!}{(k-2)!  ( k + 3)!}
= 
\frac{2^5 (k -1)}{(k+3) (k+2)}.
\end{align*}
Combining everything yields $a_{\mathcal{T} } (u_K, v_{\CR} ) = - 2 \vert K \vert (k^2 - 1) 
\Vert \nabla \lambda_{K,\mathbf{z}_1} \Vert^2 / (6 (2k +1)) < 0$ since $k \geq 3$.
\end{proof} 

\subsection{A counter example to localization}

\begin{figure}
\centering
\begin{tikzpicture}[scale=2]
\coordinate (zero) at (0,0);
\coordinate (z1) at (1,0);
\coordinate (z2) at (1,1);
\coordinate (z3) at (0,1);
\coordinate (z4) at (-1,0);
\coordinate (z5) at (0,-1);

\draw[violet, line width= 1]  (z1) -- (z2) -- (z3) -- (z4) -- (z5) -- (z1);
\draw (z4) -- (z1) -- (z3) -- (z5);
\node[anchor= north east] at (zero) {$ \mathbf{z}_0$};
\node[anchor= west] at (z1) {$ \mathbf{z}_1$};
\node[anchor= south west] at (z2) {$ \mathbf{z}_2$};
\node[anchor= south] at (z3) {$ \mathbf{z}_3$};
\node[anchor= east] at (z4) {$ \mathbf{z}_4$};
\node[anchor= north] at (z5) {$ \mathbf{z}_5$};

\node[anchor= east] at (0,.5) {$ E_0$};
\node[anchor= north] at (.5,0) {$ E_1$};
\node[anchor= west] at (0,-.5) {$ E_2$};
\node[anchor= south] at (-.5,0) {$ E_3$};
\node[anchor= north east] at (.5,.5) {$ E_4$};

\node at (barycentric cs:z1=1,z2=1,z3=1) {$K_0$};
\node at (barycentric cs:z4=1,z5=1,zero=1) {$K_1$};

\end{tikzpicture}
\hfil
\begin{tikzpicture}[scale=3.5]
\coordinate (zero) at (0,0);
\coordinate (z1) at (1,0);
\coordinate (z2) at (0,1);
\draw (zero) -- (z1) -- (z2) -- (zero);

\node at (barycentric cs:z1=1,z2=1,zero=1) {$T$};
\node[anchor= north east] at (zero) {$\mathbf{Z}_0$};
\node[anchor= north west] at (z1) {$\mathbf{Z}_1$};
\node[anchor= south east] at (z2) {$\mathbf{Z}_2$};
\node[anchor= north] at (0.5,0) {$F_2$};
\node[anchor= east] at (0,0.5) {$F_1$};
\node[anchor= south west] at (0.5,0.5) {$F_0$};
\end{tikzpicture}

\caption{\textbf{Left:} The domain $\Omega = \operatorname{int}( \operatorname{conv}\{ \mathbf{z}_1,\mathbf{z}_2,\mathbf{z}_3,\mathbf{z}_4,\mathbf{z}_5\})$ encompassed by its boundary in purple with triangulation $\mathcal{T}_0$ with the edge numbering convention and the designated triangles $K_0, K_1 \in \mathcal{T}_0$.
\textbf{Right:} The reference element $T$ with its numbering convention}
\label{Fig:Triangulation globality}
\end{figure}
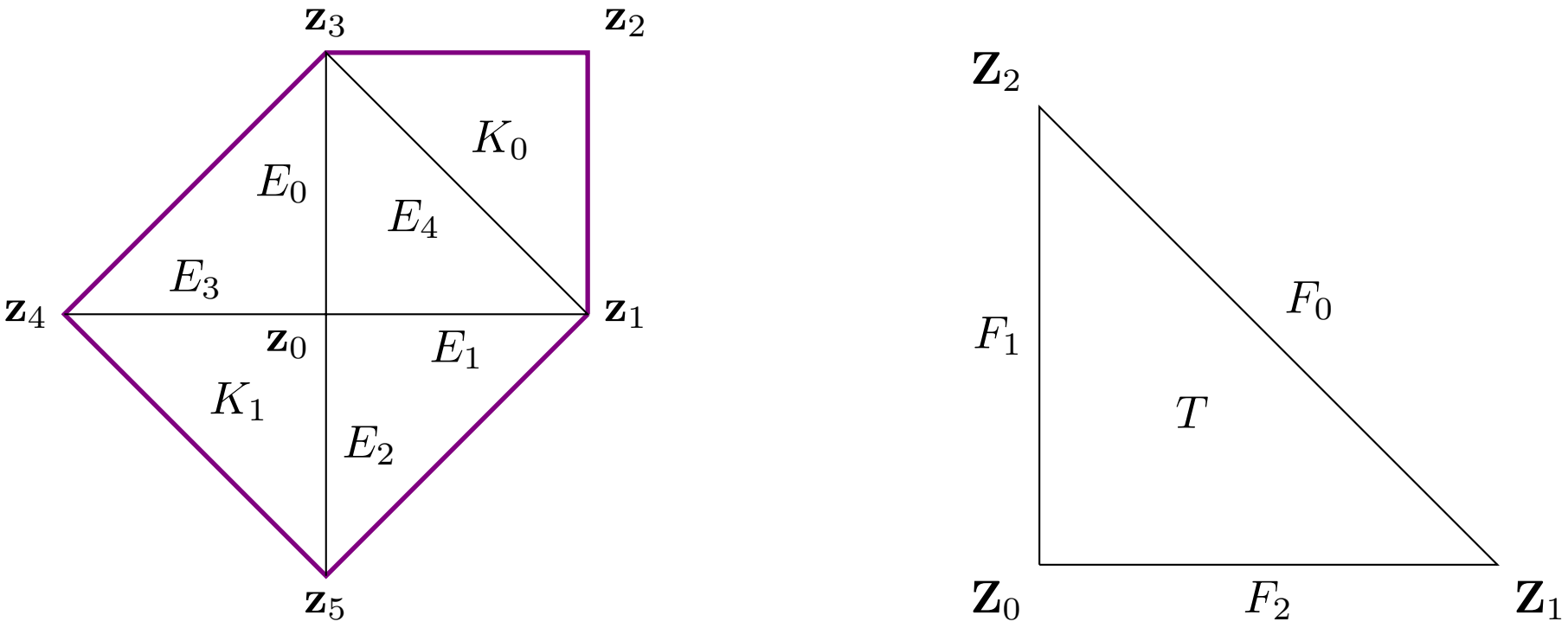

Since the quasi-interpolation operator from Proposition \ref{Prop:Quasi-Interpolation} cannot be the the orthogonal projection onto $\CR_{k,0} ( \mathcal{T} )$ with respect to the scalar product $a_{\mathcal{T}}$, one could still hope that the true orthogonal projection $\Pi_{\CR,k}^{H^1} : H_{k,0}^{\CR} ( \mathcal{T} ) \to \CR_{k,0} ( \mathcal{T} )$ can be constructed from some local quantities. However, this section provides a damper to this hope as we construct a simple mesh $\mathcal{T}_0$, as seen in Figure \ref{Fig:Triangulation globality}, on which the orthogonal projection $\Pi_{\CR,3}^{H^1} : H_{3,0}^{\CR} ( \mathcal{T} ) \to \CR_{3,0} ( \mathcal{T} )$ for the choice $k=3$ is globally supported. More specifically, we take $u_{K_0} \in H_0^1 ( \Omega )$ as constructed in \eqref{Eq:Def Counter example} with $k = 3$ and we show that $ \operatorname{supp}( \Pi_{\CR,3}^{H^1} u_{T_0} ) = \overline{\Omega}$.

\begin{remark}\label{Rem:Mathematica}
All computations in this section are performed exactly through MATHEMATICA\texttrademark, (see, \cite{Mathematica}) and the notebook is available at \cite{Git-NonLocality}.
\end{remark}

Let $\mathbf{z}_0 := (0,0)^T$ be the origin and we set $\mathbf{z}_2 := (1,0)^T$, $\mathbf{z}_2 := (1,1)^T$, $\mathbf{z}_3 := (0,1)^T$, $\mathbf{z}_4 := (-1,0)^T$ and $\mathbf{z}_5 := (0,-1)^T$. The domain $\Omega \subseteq \mathbb{R}^2$ is given by $\Omega := \operatorname{int}( \operatorname{conv}\{ \mathbf{z}_1,\mathbf{z}_2,\mathbf{z}_3,\mathbf{z}_4,\mathbf{z}_5\})$ and we consider the triangulation $\mathcal{T}_0$ as depicted in Figure \ref{Fig:Triangulation globality} (left). One easily sees that $\operatorname{card} ( \mathcal{T}_0 ) = \operatorname{card} ( \mathcal{E}_{\Omega } ( \mathcal{T} )) = 5$. Since we have three basis functions per interior edge and one per triangle, we have $\operatorname{dim} \CR_{3,0} ( \mathcal{T} ) = 20$. The first 15 degrees of freedom are associated with the edges and enumerated as follows: for all $0 \leq j \leq 4$,
\begin{align*}
\begin{matrix}
\texttt{glob\_dofs} (E_j) = (3j, 3j+1, 3j +2)
& \text{and} &
\texttt{basis} ( E_j ) = ( b_{E_j,0}, b_{E_j,1}, b_{E_j, 2}),
\end{matrix}
\end{align*}
where the basis functions $b_{E,j} \in \CR_{3,0} ( \mathcal{T} )$ are given by \cite[(4.4a) \& (4.2b)]{BS26-dRelCR}.
The remaining 5 degrees of freedom are associated with the triangles in $\mathcal{T}_0$. We make the following assignments: degree of freedom number $15$ to $\operatorname{conv} \{ \mathbf{z}_0, \mathbf{z}_1, \mathbf{z}_3\}$, number $16$ to $\operatorname{conv} \{ \mathbf{z}_0, \mathbf{z}_1, \mathbf{z_5} \}$, number $17$ to $K_1 := \operatorname{conv}\{ \mathbf{z}_1,\mathbf{z}_4,\mathbf{z}_5\}$, number $18$ to $\operatorname{conv}\{ \mathbf{z}_0, \mathbf{z}_3, \mathbf{z}_3 \}$ and finally number $19$ to $K_0 := \operatorname{conv}\{ \mathbf{z}_1,\mathbf{z}_2,\mathbf{z}_3\}$. By construction, the reference element $T$ is a member of $\mathcal{T}_0$, more precisely, $T = \operatorname{conv} \{ \mathbf{z}_0, \mathbf{z}_1, \mathbf{z}_3\}$. It is easy to see that the basis functions associated with the degrees of freedom on the triangles $K \in \mathcal{T}_0$ are the conforming bubble functions $W_K^{(1,1,1)} \in S_{k,0} ( \mathcal{T}_0 )$. 
Observe that $ \mathcal{T}_0$ is constructed in such a way that all triangles $K \in \mathcal{T}_0$ are rotated or mirrored versions of the reference element $T$. Therefore, the assembly of the global stiffness matrix $\mathbf{A} \in \mathbb{R}^{20\times 20}$ is simply adding up the appropriate values from the reference stiffness-matrix $\mathbf{A}_{T} \in \mathbb{R}^{10 \times 10}$ via affine pullbacks. To this end, a suitable parametrization of the basis functions has been chosen. For the non-conforming basis functions $b_{E,2}$ the parametrization is fixed by definition for every $E \in \mathcal{E}_{\Omega } ( \mathcal{T}_0 )$, whereas the conforming basis functions $b_{E,i}$ with $0 \leq i \leq 1$ have some freedom of choice regarding the parametrization. We chose the following parametrization of the conforming basis functions: for the edges with $\mathbf{z}_0$ as an endpoint, namely $E_j$ for $0 \leq j \leq 3$, the conforming basis functions $b_{E_j,i}$ are parametrized around $\mathbf{z}_0$. For the edge $E_4$ we choose $\mathbf{z}_3$ for the parametrization of $b_{E_4,0}$ and $b_{E_4,1}$. To utilize this chosen symmetry, we parametrized the conforming reference basis functions on $T$ as follows: on $F_0$, we take $\mathbf{Z}_2$ for the parametrization of $b_{F_0,i}$ with $0 \leq i \leq 1$. The conforming basis functions on $F_1$ and $F_0$ are parametrized around $\mathbf{Z}_0$. The volume bubble $W_T^{(1,1,1)}$ has no need of parametrization and consequently $W_K^{(1,1,1)}$ for $K \in \mathcal{T}$ is parametrization free. As mentioned, $u_{K_0} \in H_0^1 ( \Omega )$ is given by \eqref{Eq:Def Counter example}, more precisely,
$u_{K_0} = W_{K_0}^{(1,1,1)} P_{1}^{(1,3)} (1 - 2 \varphi_{\mathbf{z}_1})$. 
The right hand side vector $\mathbf{r} \in \mathbb{R}^{20}$ is thus given by $\mathbf{r} = (a_{\mathcal{T}_0} ( u_{K_0} , b_i ))_{i =0}^{19}$, where the functions $b_j$ are the associated basis functions with the global degree of freedom number $i \in \range{19}$.
The solution vector $\mathbf{s} \in \mathbb{R}^{20}$, given by $ \mathbf{s} = \mathbf{A}^{-1} \mathbf{r}$, is fully populated and reads
\begin{equation*}
\begin{split}
\mathbf{s}
= &
\left( 
-\frac{150975}{7879964} ,
-\frac{2613203}{110319496} ,
\frac{327227}{68949685} ,
-\frac{1023969}{55159748} ,
-\frac{204341}{15759928} ,
\frac{305359}{137899370} ,
\frac{501041}{275798740} ,
\frac{789227}{551597480} ,
\right.
\\
& \ \
\left.
-\frac{51551}{137899370} ,
\frac{306263}{39399820} , 
\frac{3910547}{551597480} ,
-\frac{77113}{68949685} ,
-\frac{674}{9583} ,
\frac{330}{10073} ,
\frac{599}{47915} ,
\frac{6778977}{13789937} ,
\frac{1249596}{68949685} ,
\right.
\\
& \ \
\left.
-\frac{537}{47915} ,
\frac{1496016}{68949685} ,
\frac{4105315}{13789937}
\right)^T.
\end{split}
\end{equation*}
Consequently, the $H^1$ orthogonal projection $\Pi_{\CR,3}^{H^1} u_{K_0}$ of $u_{K_0}$ is a global function, i.e., $\operatorname{supp} \Pi_{\CR,3}^{H^1} u_{K_0} = \overline{\Omega}$. In particular on $K_1 \in \mathcal{T}_0$, whos degrees of freedom do not interact with $K_0$, we have $\Pi_{\CR,3}^{H^1} u_{K_0} \vert_{K_1} \neq 0$. This can be seen from the fact that $\texttt{glob\_dofs}(K_1) = (6,7,8,9,10,11,17)$ and 
\begin{align*}
\mathbf{s} ( \texttt{glob\_dofs} (K_1 ) )
=
\left(
\frac{501041}{275798740},
\frac{789227}{551597480},
-\frac{51551}{137899370},
\frac{306263}{39399820},
\frac{3910547}{551597480},
-\frac{77113}{68949685},
-\frac{537}{47915}
\right)^T.
\end{align*}

\section{Decay estimates for the $L^2$-orthogonal projection}
\label{Sec:L2Orhto}

In \cite[Sec. 6]{DST21-SobolevLPStabilityL2} the $L^2$ projection onto the lowest order $\CR_1 ( \mathcal{T} )$ space in arbitrary spacial dimensions $d\geq2$ is investigated, based on the approach developed/presented in Section 2 of the same paper. Formally, \cite[Sec. 2]{DST21-SobolevLPStabilityL2} only considers continuous piecewise polynomials $S_k ( \mathcal{T} )$. However, the arguments presented in \cite[Sec.2]{DST21-SobolevLPStabilityL2} and by extension \cite[Sec. 2]{BY14-H1StabL2} never use the fact that only $S_k ( \mathcal{T} )$ is considered, but rather rely on the theory of linear self-adjoint elliptic operators, which are bounded. 
Therefore, we can apply the same framework to the $\CR_k ( \mathcal{T} )$ spaces for odd degree $k \geq 3$ in $2d$ verbatim. 

Following the general notation for orthogonal projections from \eqref{Eq:Notation orthogonal projection}, let $\Pi_{\CR,k}^{L^2} : L^2 ( \Omega ) \to \CR_k ( \mathcal{T} )$ be the $L^2$ orthogonal projection onto $\CR_k ( \mathcal{T} )$. Furthermore, let $\delta_{\CR}$ be an integer valued symmetric distance function on the power set of $\mathcal{T}$, such that $\delta_{\CR} (K, K^{\prime}) = 1$ if and only if $K \cap K^{\prime} \in \mathcal{E} ( \mathcal{T} )$. See \cite[Def. 6.3]{DST21-SobolevLPStabilityL2} for reference. For any sub-mesh $\mathcal{S} \subseteq \mathcal{T}$, we write $\omega_{\mathcal{S}} := \bigcup_{K \in \mathcal{S}} K$ for the area covered by $\mathcal{S}$ in $\Omega$. 
\begin{theorem}[{\cite[Prop. 2.2]{DST21-SobolevLPStabilityL2},\cite[Lem. 3.1]{BY14-H1StabL2}}]
\label{Thm:Main2}
There exists a finite constant $\kappa > 0$, depending on the polynomial degree $k$, which induces $q := (\sqrt{\kappa} - 1)/(\sqrt{\kappa} +1) < 1$,  such that any two sub-meshes $\mathcal{S}, \mathcal{S}^{\prime} \subseteq \mathcal{T}$, 
\begin{align}
\Vert \Pi_{\CR,k}^{L^2} ( u \vert_{\omega_{\mathcal{S}}}) \Vert_{L^2 ( \omega_{\mathcal{S}^{\prime}} )}
& \leq
\frac{2 q^{\delta_{\CR}( \mathcal{S},\mathcal{S}^{\prime} )- 1}}{1+ q^{2(\delta_{\CR}( \mathcal{S},\mathcal{S}^{\prime} )- 1))}}
\Vert u \Vert_{L^2 ( \omega_{\mathcal{S}} )}
\qquad 
\forall u \in L^2 ( \Omega ).
\label{Eq:Decay estimate CR}
\end{align}
\end{theorem}

\subsection{Proof of Theorem \ref{Thm:Main2}}
\label{SubSec:ProofDecay}

Since $\CR_k ( \mathcal{T} )$ does not seem to posses a straight forward direct decomposition into local subspaces as presented in \cite[Sec. 2 \& 6]{DST21-SobolevLPStabilityL2} for $S_k ( \mathcal{T} )$ and $\CR_1 ( \mathcal{T} )$, we we combine the approach presented in \cite[Sec. 2]{BY14-H1StabL2} together with the techniques of \cite[Sec. 2]{DST21-SobolevLPStabilityL2}. Thus, we first decompose $\CR_k ( \mathcal{T} )$ and $\Pi_{\CR,k}^{L^2}$ into
\begin{align}
\begin{matrix}
\CR_k ( \mathcal{T} )
&:=
S_{k,0}^{\mathcal{E}} ( \mathcal{T} )
\oplus
S_{k,0}^{\mathcal{E}} ( \mathcal{T} )^{\perp},
& \text{and}&
\Pi_{\CR,k}^{L^2}
=
\Pi_{S,k}^{L^2} 
+
\Pi_{S^{\perp},k}^{L^2}.
\end{matrix}
\label{Eq:OrthoDecomp CRk}
\end{align}
Here, we set $S_{k,0}^{\mathcal{E}} ( \mathcal{T} ) := \{ u_0 \in S_k ( \mathcal{T} ) \; \vert \; u_0 \vert_E = 0 \ \forall E \in \mathcal{E} ( \mathcal{T} ) \}$ with its $L^2$ orthogonal complement $S_{k,0}^{\mathcal{E}} ( \mathcal{T} )^{\perp} 
:= \{ u_{\CR} \in \CR_k ( \mathcal{T} ) \; \vert \; (u_{\CR}, v)_{L^2 ( \Omega )} = 0 \ \forall v \in S_{k,0}^{\mathcal{E}} ( \mathcal{T} ) \}$ and denote by $\Pi_{S,k}^{L^2} : L^2 ( \Omega ) \to S_{k,0}^{\mathcal{E}} ( \mathcal{T} )$ and $\Pi_{S^{\perp},k}^{L^2}: L^2 ( \Omega ) \to S_{k,0}^{\mathcal{E}} ( \mathcal{T} )^{\perp}$ the $L^2$ orthogonal projections onto their respective (sub-)spaces. 
It is easy to see (cf. \eqref{Eq:Explicit descrp PiS}) that 
\begin{align}
\Vert \Pi_{S,k}^{L^2} ( u \vert_K ) \Vert_{L^2 ( K^{\prime} )}
&=
\Vert \Pi_{S,k}^{L^2} ( u \vert_K ) \Vert_{L^2 ( K )}
\delta_{K, K^{\prime}}
\qquad \forall K, K^{\prime} \in \mathcal{T}.
\label{Eq:Locallity L2 Proj on Bubbles}
\end{align}
The following lemma characterizes the space $S_{k,0}^{\mathcal{E}} ( \mathcal{T} )^{\perp}$.

\begin{lemma} \label{Lem:Orthogonal compliment decomposition}
\begin{enumerate}
\item For every edge $E \in \mathcal{E} ( \mathcal{T} )$ there exists a subspace $S_E \subseteq \CR_k ( \mathcal{T} )$ such that $\operatorname{supp} u_E = \omega_{\mathcal{T}_E}$ for all $u_E \in \mathcal{S}_E$ and which decompose $S_{k,0}^{\mathcal{E}} ( \mathcal{T} )^{\perp}$ into
\begin{align}
S_{k,0}^{\mathcal{E}} ( \mathcal{T} )^{\perp}
=
\bigoplus_{E \in \mathcal{E} ( \mathcal{T} ) }
S_E.
\label{Eq:Orthogonal complement decomposition}
\end{align}
\item For every $u_{\perp} \in S_{k,0}^{\mathcal{E}} ( \mathcal{T} )^{\perp}$ there exist unique functions $u_{\perp}^E \in S_E$ satisfying
\begin{align}
C_1^{-1} 
\sum_{E \in \mathcal{E} ( \mathcal{T} )} 
\Vert u_{\perp}^E \Vert_{L^2 ( \omega_{\mathcal{T}_E} )}^2
&
\leq
\Vert u_{\perp} \Vert_{L^2 ( \Omega )}^2
\leq 
C_2
\sum_{E \in \mathcal{E} ( \mathcal{T} )}
\Vert u_{\perp}^E \Vert_{L^2 ( \omega_{\mathcal{T}_E} )}^2,
\label{Eq:Properties of the decomposition}
\end{align}
where $C_1, C_2 > 0$ depend on the polynomial degree $k \geq 3$ and the shape-regularity constant $\gamma_{\mathcal{T}} >0$ but are independent of $\operatorname{card} \mathcal{E} ( \mathcal{T} )$.
\end{enumerate}
\end{lemma}



The proofs \eqref{Eq:Orthogonal complement decomposition} and \eqref{Eq:Properties of the decomposition} are given in Section \ref{SubSec:Auxilliary results}. A direct consequence of these two equation concerns the operator $Q: L^2 ( \Omega ) \to S_{k,0}^{\mathcal{E}} ( \mathcal{T} )^{\perp}$ given by
\begin{align}
Q u
&:=
\sum_{E \in \mathcal{E} ( \mathcal{T} )}
\Pi_E^{L^2} u 
\qquad \forall u \in L^2 ( \Omega ),
\label{Eq:Approx ortho projection}
\end{align}
where  $\Pi_E^{L^2} : L^2 ( \Omega ) \to S_E$ are the $L^2$ orthogonal projections onto $S_E$. We make two observations about the operator $Q$. The first is summarized in the following proposition, which is a direct application of \cite[Thm. 8.1]{Y93-oldNewProofsMultiGrid}. Therefore a proof is omitted.

\begin{proposition}[{\cite[Thm. 8.1]{Y93-oldNewProofsMultiGrid}}] \label{Prop:Props Approx ortho projection}
The operator $Q$ from \eqref{Eq:Approx ortho projection} is self-adjoint and all eigenvalues $\lambda$ of $Q \vert_{S_{k,0}^{\mathcal{E}} ( \mathcal{T} )^{\perp}}$ are bound from above and below by the constants $C_1, C_2 > 0$ from \eqref{Eq:Properties of the decomposition}, i.e.,
\begin{align}
C_1^{-1} \leq \lambda \leq C_2.
\label{Eq:Props Approx ortho projection}
\end{align}
\end{proposition}

\begin{figure}
\centering
\begin{tikzpicture}[scale=.7]
\coordinate (zero) at (0,0);
\coordinate (ref) at (1,0);
\coordinate (z2) at ($(zero)!2!80:(ref)$);
\coordinate (z3) at ($(zero)!2.5!150:(ref)$);
\coordinate (z4) at ($(zero)!2.2!20:(ref)$);
\coordinate (z5) at ($(z2)!0.93!50:(z4)$);
\coordinate (z6) at ($(z3)!0.93!50:(z2)$);
\coordinate (z7) at ($(z3)!0.65!290:(zero)$);
\coordinate (z8) at ($(zero)!1.5!330:(ref)$);

\coordinate (z41) at ($(z4)!0.93!170:(z2)$);
\coordinate (z42) at ($(z4)!.8!250:(z2)$);
\coordinate (z21) at ($(z2)!.8!105:(z4)$);

\coordinate (z31) at ($(z3)!.8!125:(z2)$);
\coordinate (z32) at ($(z3)!.7!180:(z2)$);

\coordinate (zero1) at ($(zero)!1.5!270:(ref)$);

\draw[line width = 1, violet]  (z2) --(z3) -- (zero) -- (z4) -- (z2);
\draw [line width = 1, olive] (z4) -- (z5) -- (z2) -- (z6) -- (z3) -- (z7) -- (zero) --(z8) --(z4);
\draw[line width = 1, red] (z4) -- (z42) -- (z5) -- (z21) -- (z6) -- (z31) -- (z3) -- (z32) -- (z7) -- (zero1) -- (z8) -- (z41) -- (z4);

\draw (z2) -- (zero);
\draw (z41) -- (z42);
\draw (z31) -- (z32);
\draw (z2) -- (z21);
\draw (zero) -- (zero1);

\node at (barycentric cs:zero=2,z2=1,z3=1) {$K$};
\node at (barycentric cs:zero=1,z2=1,z4=1) {$K^{\prime}$};

\node at (barycentric cs:z6=1,z2=.6,z3=1) {$\mathcolor{olive}{\mathcal{S}^{1}}$};
\node at (barycentric cs:z31=1,z3=.5,z6=1) {$\mathcolor{red}{\mathcal{S}^2}$};
\node at (barycentric cs:zero=.31,z2=1,z3=1) {$\mathcolor{violet}{\mathcal{S}}$};

\end{tikzpicture}
\caption{For $\mathcal{S} := \{K,K^{\prime}\}$, the areas $\omega_{\mathcal{S}}$, $\omega_{\mathcal{S}^1}$ and $\omega_{\mathcal{S}^2}$ are encircled by the purple, olive and red lines respectively.}
\label{Fig:Layers}
\end{figure}
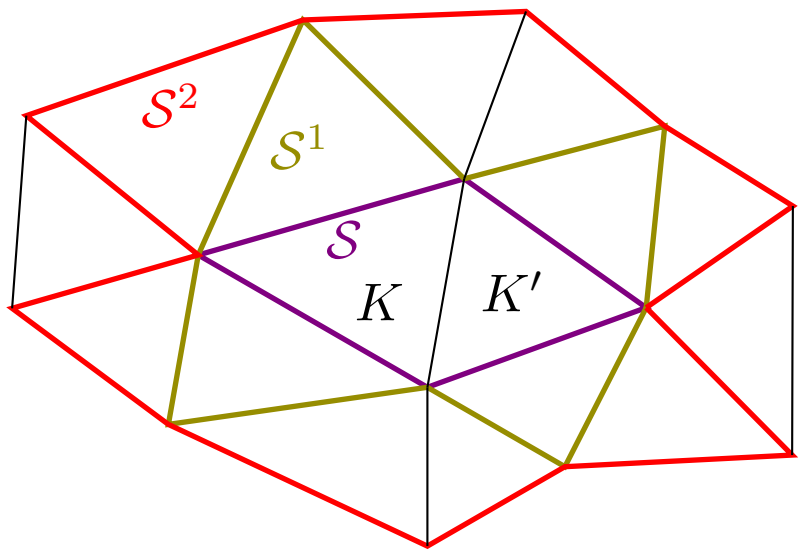
The second observation concerns the support of $Q u$ for some locally supported source $u \in L^2 ( \Omega )$. For this consider any sub-mesh $\mathcal{S} \subseteq \mathcal{T}$ and set $\mathcal{S}^{\ell} := \{K \in \mathcal{T} \; \vert \; \delta_{\CR} ( K , \mathcal{S} ) \leq \ell \}$. Since $\mathcal{S}^0 = \mathcal{S}$ by definition, we drop the superscript. See Figure \ref{Fig:Layers} of an example for $\ell \in \{0,1,2\}$. By construction we have that $\mathcal{S}^{\ell} \subseteq \mathcal{S}^{\ell +1}$ for all $\ell \in \mathbb{N}_0$. Since $\Pi_E^{L^2}$ is the orthogonal projection onto $S_E$ for any $E \in \mathcal{E} ( \mathcal{T} )$, with $\operatorname{supp} u_E = \omega_{\mathcal{T}_E}$ for every $u_E \in S_E$, we conclude that $\Pi_E^{L^2} u = 0$ if $\vert \operatorname{supp} u \cap \omega_{\mathcal{T}_E} \vert = 0$. Consequently, we have that
\begin{align}
\begin{matrix}
Q ( u \vert_{\omega_{\mathcal{S}}} )
=
\displaystyle{\sum_{E \in \mathcal{E} ( \mathcal{S} )} \Pi_E^{L^2} u \vert_{\omega_{\mathcal{S}}}},
& \text{and} &
\operatorname{supp} Q (u \vert_{\omega_{\mathcal{S}}} ) \subseteq \omega_{\mathcal{S}^1}
\end{matrix}.
\label{Eq:Locally supported source in Q}
\end{align}
Equation \eqref{Eq:Locally supported source in Q} coincides with \cite[(C4)]{DST21-SobolevLPStabilityL2}.
We now have gathered all the ingredients for the proof of Theorem \ref{Thm:Main2}. We make heavy use of the techniques and results from \cite[Sec. 2]{DST21-SobolevLPStabilityL2} and \cite[Sec. 2]{BY14-H1StabL2}

\begin{proof}[Proof of Theorem \ref{Thm:Main2}]
Consider any $u \in L^2 ( \Omega )$ and any sub-mesh $\mathcal{S} \subseteq \mathcal{T}$.
Trough a fixed point iteration, with starting point $u_{\mathcal{S}}^0 = 0$, we generate the sequence $u_{\mathcal{S}}^{\ell} \in S_{k,0}^{\mathcal{E}} ( \mathcal{T} )$ via
\begin{align*}
u_{\mathcal{S}}^{\ell+1}
&:=
u_{\mathcal{S}}^{\ell} - Q(u_{\mathcal{S}}^{\ell} - u \vert_{\omega_{\mathcal{S}}}).
\end{align*}
Clearly, we have that
\begin{align}
u_{\mathcal{S}}^{\ell +1 } - u \vert_{\omega_{\mathcal{S}}}
&=
( \operatorname{Id} - Q ) ( u_{\mathcal{S}}^{\ell} - u \vert_{\omega_{\mathcal{S}}} ).
\label{Eq:Error description}
\end{align}
Here $\operatorname{Id}$ denotes the identity operator.
Since $Q$ is self-adjoint (cf. Proposition \ref{Prop:Props Approx ortho projection}). We follow the arguments of \cite[Lem. 2.1]{DST21-SobolevLPStabilityL2} and obtain that $Q = \Pi_{S^{\perp},k}^{L^2} Q = Q \Pi_{S^{\perp},k}^{L^2}$. 
From this point onward, we can follow the arguments from  \cite[(2.2)]{DST21-SobolevLPStabilityL2} to the end of the proof of Proposition 2.2 of \cite{DST21-SobolevLPStabilityL2} verbatim. For completion and the mismatch in notation, we recall the details here.
With this and \eqref{Eq:Error description}, we follow the arguments for \cite[(2.3)]{DST21-SobolevLPStabilityL2} verbatim and obtain
\begin{align}
u_{\mathcal{S}}^{\ell} - \Pi_{S^{\perp},k}^{L^2} ( u \vert_{\omega_{\mathcal{S}}} )
&=
(\operatorname{Id} - Q )^{\ell} 
(u_{\mathcal{S}}^0 - \Pi_{S^{\perp},k}^{L^2} u \vert_{\omega_{\mathcal{S}}} ).
\label{Eq:Approximate error}
\end{align}
Let $a_{\ell,j} \in \mathbb{R}$ be the optimal coefficients for the polynomially accelerated subspace method as described in \cite[Lem. 2.3]{BY14-H1StabL2} which refers to \cite[Sec. 8.2]{DH-NumAnalysis} and set 
$
w_{\ell} 
:= 
\sum_{j=0}^{\ell}
a_{\ell,j} u_{\mathcal{S}}^{\ell}
\label{Eq:Poly Accel}
$. 
Since a simple induction argument based on \eqref{Eq:Locally supported source in Q} reveals that $\operatorname{supp} u_{\mathcal{S}}^{\ell} \subseteq \omega_{\mathcal{S}^{\ell}}$ for all $\ell \in \mathbb{N}_0$, we conclude that $\operatorname{supp} w_{\ell} \subseteq \omega_{\mathcal{S}^{\ell}}$. Consequently, if $\mathcal{S}^{\prime} \subseteq \mathcal{T}$ is a separate sub-mesh, then setting $\ell := \delta_{\CR} ( \mathcal{S}^{\prime}, \mathcal{S} ) - 1$ and $\mathbbm{1}_{\omega_{\mathcal{S}^{\prime}}}$ to be the indicator function of the area $\omega_{\mathcal{S}^{\prime}}$, we obtain
\begin{align*}
\Vert 
\Pi_{\CR,k}^{L^2} 
( u \vert_{\omega_{\mathcal{S}}}) 
\Vert_{L^2 ( \omega_{\mathcal{S}^{\prime}} )}
&\overset{\eqref{Eq:Locallity L2 Proj on Bubbles}}{=}
\Vert \Pi_{S^{\perp},k}^{L^2} ( u \vert_{\omega_{\mathcal{S}}}) \Vert_{L^2 ( \omega_{\mathcal{S}^{\prime}} )}
=
\Vert
\mathbbm{1}_{\omega_{\mathcal{S}^{\prime}}}
( w_{\ell} 
-
\Pi_{S^{\perp},k}^{L^2} ( u \vert_{\omega_{\mathcal{S}}})) 
\Vert_{L^2 ( \Omega )}
\\
&\leq
\Vert
 w_{\ell} 
-
\Pi_{S^{\perp},k}^{L^2} ( u \vert_{\omega_{\mathcal{S}}})
\Vert_{L^2 ( \Omega )}
\end{align*}

By setting $\kappa := \operatorname{cond}_2 ( Q \vert_{S_{k,0}^{\mathcal{E}} ( \mathcal{T} )^{\perp}} )$ as the condition number of the restricted operator $Q \vert_{S_{k,0}^{\mathcal{E}} ( \mathcal{T} )^{\perp}}$, the same arguments as for \cite[(2.7)]{DST21-SobolevLPStabilityL2}, together with $w_0 = u_{\mathcal{S}}^0 = 0$, yield
\begin{align*}
\Vert 
\Pi_{\CR,k}^{L^2} 
( u \vert_{\omega_{\mathcal{S}}}) 
\Vert_{L^2 ( \omega_{\mathcal{S}^{\prime}} )}
&\leq
\Vert
 w_{\ell} 
-
\Pi_{S^{\perp},k}^{L^2} ( u \vert_{\omega_{\mathcal{S}}})
\Vert_{L^2 ( \Omega )}
\leq
\frac{2 q^{\ell}}{1 + q^{2\ell}}
\Vert \Pi_{S^{\perp},k}^{L^2} ( u \vert_{\omega_{\mathcal{S}}}) \Vert_{L^2 ( \Omega )}
\leq
\frac{2 q^{\ell}}{1 + q^{2\ell}}
\Vert u \Vert_{L^2 ( \omega_{\mathcal{S}} )},
\end{align*}
with $q := (\sqrt{\kappa} - 1)/(\sqrt{\kappa} +1)$.
\end{proof}

\begin{remark} \label{Rem:Computable decay rates}
From Proposition \ref{Prop:Props Approx ortho projection}, it is clear that $\kappa \leq C_1 C_2$. Some elementary computation implies that $x \mapsto (x -1)/(x+1)$ is a strictly increasing function. Thus we have that $q \leq (\sqrt{ C_1 C_2} - 1 )/(\sqrt{C_1 C_2} + 1) =: q_{\max}$. Since $q_{\max} < 1$, similar computations yield that $q \to 2q^{\ell} /(1 + q^{2\ell})$ is also strictly increasing in $q$. Thus if $C_1, C_2 > 0$ can be computed explicitly, then we obtain an computable decay rate, i.e., for $\ell := \delta_{\CR} ( \mathcal{S}^{\prime} , \mathcal{S} )-1$,
 \begin{align}
\Vert 
\Pi_{\CR,k}^{L^2} 
( u \vert_{\omega_{\mathcal{S}}}) 
\Vert_{L^2 ( \omega_{\mathcal{S}^{\prime}} )}
&\leq
\frac{2 q_{\max}^{\ell}}{1 + q_{\max}^{2 \ell}}
\Vert u \Vert_{L^2 ( \omega_{\mathcal{S}} )}.
\end{align}
\end{remark}

\subsection{Proof of auxilliary results}
\label{SubSec:Auxilliary results}
This section is dedicated to proving \eqref{Eq:Locallity L2 Proj on Bubbles} -- \eqref{Eq:Properties of the decomposition}. We first observe that for any $u \in S_{k,0}^{\mathcal{E}} ( \mathcal{T} )$, $\left. u \vert_K \right\vert_{\partial K} = 0$. Therefore, there exists a $u_K \in S_{k-3} ( \mathcal{T} )$ such that $u \vert_K = W_K^{(1,1,1)} \vert_K u_K$. This observation allows us to build an orthogonal basis for $S_{k,0}^{\mathcal{E}} ( \mathcal{T} )$.

\begin{lemma}\label{Lem:Orthogonal basis}
For every $K \in \mathcal{T}$ and $\mathbf{m} \in  \multirange{2}{k-3}$, let $b_{K,\mathbf{m}}^{L^2} \in S_{k,0}^{\mathcal{E}} ( \mathcal{T} )$ be given by
\begin{align}
\begin{matrix}
b_{K,\mathbf{m}}^{L^2}
=
W_K^{(1,1,1)} P_{K,\mathbf{m}}^{(2,2,2)}
& \text{with}&
\mathcal{B} ( S_{k,0}^{\mathcal{E}} ( \mathcal{T}) )
:=
\{ b_{K,\mathbf{m}} \; \vert \; K \in \mathcal{T}, \ \mathbf{m} \in \multirange{2}{k-3} \}
\end{matrix}
\label{Eq:Def L2 ortho basis SkE}
\end{align}
and $ P_{K,\mathbf{m}}^{(2,2,2)} \in S_{k-3} ( \mathcal{T} )$ as in \eqref{Eq:Bivariate ortho poly}. Then $S_{k,0}^{\mathcal{E}} ( \mathcal{T} ) = \operatorname{span} \mathcal{B} ( S_{k,0}^{\mathcal{E}} ( \mathcal{T}) )$.
\end{lemma}

\begin{proof}
Indeed, we have $b_{K,\mathbf{m}}^{l^2} \in \mathcal{S}_{k,0}^{\mathcal{E}} ( \mathcal{T} )$ for all $K \in \mathcal{T}$ and $\mathbf{m} \in \multirange{2}{k-3}$, since $W_K^{(1,1,1)} = \prod_{\mathbf{z} \in \mathcal{V} (K )} \varphi_{\mathbf{z}} \in S_{3,0}^{\mathcal{E}} ( \mathcal{T} )$ by construction and $P_{K, \mathbf{m}}^{(1,1,1)} \in S_{k-3} ( \mathcal{T} )$, see \eqref{Eq:Bivariate ortho poly}, by definition. From the support properties of the weight function $W_K^{(1,1,1)}$, we obtain
\begin{align*}
(b_{K,\mathbf{m}}^{L^2} , b_{K^{\prime}, \mathbf{m}^{\prime}}^{L^2} )_{L^2 ( \Omega )}
&=
(W_K^{(1,1,1)} P_{K,\mathbf{m}}^{(2,2,2)}, W_{K^{\prime}}^{(1,1,1)} P_{K^{\prime},\mathbf{m}}^{(2,2,2)} )_{L^2 ( \Omega )}
=0
\end{align*}
for all $K \neq K^{\prime}$. If $K = K^{\prime}$, an application of \eqref{Eq:Bivariate orthogonality} yields
\begin{align*}
(b_{K,\mathbf{m}}^{L^2} , b_{K, \mathbf{m}^{\prime}}^{L^2} )_{L^2 ( \Omega )}
&=
(W_K^{(2,2,2)} P_{K,\mathbf{m}}^{(2,2,2)},  P_{K,\mathbf{m}^{\prime}}^{(2,2,2)} )_{L^2 ( \Omega )}
= C_{\mathbf{m}}^{(2,2,2)} 
\frac{\vert K \vert}{\vert T \vert} 
\delta_{\mathbf{m},\mathbf{m}^{\prime}}.
\end{align*}
The combination of the last two equations shows that the set $\mathcal{B} ( S_{k,0}^{\mathcal{E}} ( \mathcal{T} ))$ is biorthogonal and therefore linearly independent and thus a simple dimension counting argument concludes the proof.
\end{proof}

The biorthogonality of $\mathcal{B} ( S_{k,0}^{\mathcal{E}} ( \mathcal{T} ))$ gives us an explicit description of the $L^2$ orthogonal projection $\Pi_{S,k}^{L^2}$ onto $S_{k,0}^{\mathcal{E}} ( \mathcal{T} )$. Namely,
\begin{align}
\Pi_{S,k}^{L^2} u
&=
\sum_{K \in \mathcal{T}}
\sum_{\mathbf{m} \in \multirange{2}{k-3}}
\frac{(u, b_{K,\mathbf{m}}^{L^2})_{L^2 ( K )}}{\Vert b_{K,\mathbf{m}}^{L^2} \Vert_{L^2 ( K )}^2} b_{K,\mathbf{m}}^{L^2}
\qquad
\forall u \in L^2 ( \Omega ).
\label{Eq:Explicit descrp PiS}
\end{align}
Then the support properties of the functions $b_{K,\mathbf{m}}^{L^2}$ and \eqref{Eq:Explicit descrp PiS} imply \eqref{Eq:Locallity L2 Proj on Bubbles}. From Lemma \ref{Lem:Orthogonal basis} together with the basis description of $\CR_k ( \mathcal{T} )$ in \cite[p. 9]{BS26-dRelCR} and \cite[Prop. 4.2]{BS26-dRelCR}, it is clear that the $L^2$ orthogonal complement $S_{k,0}^{\mathcal{E}} ( \mathcal{T} )^{\perp}$ of $S_{k,0}^{\mathcal{E}} ( \mathcal{T} )$ is uniquely defined by its polynomial edge moments, see Proposition \ref{Prop:Unisolvent functionals} below. Hence for every edge $E \in \mathcal{E} ( \mathcal{T} )$ and $j \in \range{k-1}$ we set $b_{E,j}^{L^2} \in \CR_k ( \mathcal{T} )$ as
\begin{align}
b_{E,j}^{L^2} 
&:=
b_{E,j} 
-
\Pi_{S,k}^{L^2} b_{E,j},
\label{Eq:Def edge functions SkE perp}
\end{align}
where $b_{E,j} \in \CR_k ( \mathcal{T} )$ given by \cite[(4.2a) \& (4.2b)]{BS26-dRelCR}. We collect the functions $b_{E,j}^{L^2}$ in the sets $\mathcal{B}_E := \{ b_{E,j}^{L^2} \in \CR_k ( \mathcal{T} ) \; \vert \; j \in \range{k-1} \}$ and we set $S_E := \operatorname{span} \mathcal{B}_E$ for all $E \in \mathcal{E} ( \mathcal{T} )$. We now have all the ingredients to prove \eqref{Eq:Orthogonal complement decomposition}.

\begin{proof}[Proof of \eqref{Eq:Orthogonal complement decomposition}]
Since $b_{E,j}^{L^2} \in S_{k,0}^{\mathcal{E}} ( \mathcal{T} )^{\perp}$ for all $j \in \range{k-2}$ by definition, $S_E \subseteq S_{k,0}^{\mathcal{E}} ( \mathcal{T} )^{\perp}$ for all $E \in \mathcal{E} ( \mathcal{T} )$ follows immediately. 
Since $\operatorname{supp} b_{E,j} = \omega_{\mathcal{T}_E}$ we conclude that $\operatorname{supp} b_{E,j}^{L^2} = \omega_{\mathcal{T}_E}$ through an application of \eqref{Eq:Locallity L2 Proj on Bubbles}. As a result of this local support property, the spaces $S_E \subseteq \CR_k ( \mathcal{T} )$ are linearly independent. Another dimension counting argument using the basis description of $\CR_k ( \mathcal{T} )$ in \cite[p. 9]{BS26-dRelCR} concludes the proof.
\end{proof}

As mentioned above the space $S_{k,0}^{\mathcal{E}} ( \mathcal{T} )$ is uniquely defined by polynomial edge moments. To clarify this notion, we have the following proposition.

\begin{proposition}[{\cite[Lem. 30 (69)]{BohneSauterCiarletdD},\cite[Prop. 4.2]{BS26-dRelCR}}]\label{Prop:Unisolvent functionals}
For each pair $(E,j) \in \mathcal{E} ( \mathcal{T}) \times \range{k-1}$, let $F_{E,j} : \CR_k ( \mathcal{T} ) \to \mathbb{R}$ be given by \cite[(4.4) \& (4.5)]{BS26-dRelCR}. Then, it holds that
\begin{align}
F_{E,j} ( b_{E^{\prime},j^{\prime}}^{L^2}) 
&=
\delta_{E,E^{\prime}}
\delta_{j,j^{\prime}}.
\qquad
\forall E, E^{\prime} \in \mathcal{E} ( \mathcal{T} ), \
j,j^{\prime} \in \range{k-1}.
\label{Eq:Unisolvent functionals}
\end{align}
\end{proposition}

\begin{proof}
This is a direct consequence of the fact that $b_{K,\mathbf{m}}^{L^2} \vert_E = 0$ for all $E \in \mathcal{E} ( \mathcal{T})$, $K \in \mathcal{T}$ and $\mathbf{m} \in \multirange{2}{k-3}$ by construction, together with \cite[(4.6a)]{BS26-dRelCR}, which yield $F_{E,j} ( b_{E^{\prime},j^{\prime}}^{L^2} )
=
F_{E,j} ( b_{E^{\prime},j^{\prime}} )
=
\delta_{E,E^{\prime}}
\delta_{j,j^{\prime}}$
for all $E, E^{\prime} \in \mathcal{E} ( \mathcal{T} )$ and $j,j^{\prime} \in \range{k-1}$. 
\end{proof}

We make use of \eqref{Eq:Unisolvent functionals} to construct a local interpolation operator $I_E : S_{k,0}^{\mathcal{E}} ( \mathcal{T} )^{\perp} \to S_E$ given by
\begin{align}
I_E u_{\perp} :=
\sum_{j = 0}^{k-1}
F_{E,j} ( u_{\perp})
b_{E,j}^{L^2}
\qquad
\forall u_{\perp} \in S_{k,0}^{\mathcal{E}} ( \mathcal{T})^{\perp}.
\label{Eq:Def edge quasi-interpolation}
\end{align}

\begin{lemma}\label{Lem:Stability of quasi interpolation}
There exists a constant $C_{\operatorname{stab}} > 0$ solely depending on the odd polynomial degree $k \geq 1$, such that for all $E \in \mathcal{E} ( \mathcal{T} )$, we have that
\begin{align}
\Vert I_E u_{\perp} \Vert_{L^2 ( \omega_{\mathcal{T}_E} )}^2
& \leq
C_{\operatorname{stab}}
\Vert u_{\perp} \Vert_{L^2 ( \omega_{\mathcal{T}_E} )}^2
\qquad
\forall E \in \mathcal{E} ( \mathcal{T} ), \
u_{\perp} \in S_{k,0}^{\mathcal{E}} ( \mathcal{T} )^{\perp}.
\label{Eq:Local stability}
\end{align}
\end{lemma}

The proof of this lemma requires some technical estimates which are given in the appendix.

\begin{proof}
We chose any $E \in \mathcal{E} ( \mathcal{T} )$ and $u_{\perp} \in S_{k,0}^{\mathcal{E}} ( \mathcal{T} )^{\perp}$. For any $K \in \mathcal{T}_E$, the definition of $I_E$ in \eqref{Eq:Def edge quasi-interpolation}, together with Lemmata \ref{A:Lem:Functonal estimate} and \ref{A:Lem:L2basis function norm estimate} reveals
\begin{align*}
\Vert I_E u_{\perp} \Vert_{L^2 ( K )}^2
& \leq
k 
\sum_{j = 0}^{k-1}
\vert F_{E,j} ( u_{\perp} ) \vert^2 
\Vert b_{E,j}^{L^2} \Vert_{L^2 ( K )}^2
\leq
k^2
\frac{(k+2)(k+1)^3(4+k(k+1))}{2 \vert K \vert}
\frac{2}{3} \vert K \vert
\Vert u_{\CR} \Vert_{L^2 ( K )}^2
\\
&=
\frac{(k+2)(k+1)^3 k^2 (4+k(k+1))}{3}
\Vert u_{\CR} \Vert_{L^2 ( K )}^2.
\end{align*}
Thus setting $C_{\operatorname{stab}} := 2 (k+2)(k+1)^3 k^2 (4+k(k+1))/3$ concludes the proof.
\end{proof}

Lemma \ref{Lem:Stability of quasi interpolation} is the final building block for the proof of \eqref{Eq:Properties of the decomposition}.

\begin{proof}[Proof of \eqref{Eq:Properties of the decomposition}]
Note that \eqref{Eq:Orthogonal complement decomposition} directly implies the unique existence of $u_{\perp}^E \in S_E$ for every $E \in \mathcal{E} ( \mathcal{T} )$ satisfying $u_{\perp} = \sum_{E \in \mathcal{E} ( \mathcal{T} )} u_{\perp}^{E}$. This and the local support properties of the functions $u_{\perp}^E$ will give us an estimate for $C_2 >0$. To this end let us consider any $K \in \mathcal{T}$. Recall that $K \subseteq \operatorname{supp} b_{E,j}^{L^2}$ if and only if $E \in \mathcal{E} ( K )$, by construction. Thus, we compute that
\begin{align*}
\Vert u_{\perp} \Vert_{L^2 ( K )}^2 
&=
\Vert 
\sum_{E \in \mathcal{E} ( K )}
u_{\perp}^E 
\Vert_{L^2 ( K )}^2
\leq
3 
\sum_{E \in \mathcal{E} ( K )}
\Vert
u_{\perp}^E 
\Vert_{L^2 ( K )}^2.
\end{align*}
Thus we have obtain
\begin{align*}
\Vert u_{\perp} \Vert_{L^2 ( \Omega )}^2
&=
\sum_{K \in \mathcal{T} }
\Vert u_{\perp} \Vert_{L^2 ( K )}^2
\leq
3
\sum_{K \in \mathcal{T} }
\sum_{E \in \mathcal{E} ( K )}
\Vert
u_{\perp}^E 
\Vert_{L^2 ( K )}^2
\leq
3
\sum_{E \in \mathcal{E} ( \mathcal{T} )}
\sum_{K \in \mathcal{T}_E }
\Vert
u_{\perp}^E 
\Vert_{L^2 ( K )}^2
\\
&=
3
\sum_{E \in \mathcal{E} ( \mathcal{T} )}
\Vert
u_{\perp}^E 
\Vert_{L^2 ( \omega_{\mathcal{T}_E} )}^2
\end{align*}
and we set $C_2 := 3 > 0$.
We further observe that \eqref{Eq:Unisolvent functionals} combined with the definition of the quasi-interpolation operator $I_E$ in \eqref{Eq:Def edge quasi-interpolation} reveals
\begin{align}
u_{\perp}^E = I_E u_{\perp}.
\label{Eq:Properties of the decomposition - interpolation}
\end{align}
Hence, we use Lemma \ref{Lem:Stability of quasi interpolation} \eqref{Eq:Local stability} and compute that
\begin{align*}
\sum_{E \in \mathcal{E} ( \mathcal{T} )} 
\Vert u_{\perp}^E \Vert_{L^2 ( \omega_{\mathcal{T}_E} )}^2
&\overset{\eqref{Eq:Properties of the decomposition - interpolation}}{=}
\sum_{E \in \mathcal{E} ( \mathcal{T} )} 
\Vert I_E u_{\perp} \Vert_{L^2 ( \omega_{\mathcal{T}_E} )}^2
\leq
C_{\operatorname{stab}}
\sum_{K \in \mathcal{T} }
\Vert u_{\perp} \Vert_{L^2 ( \omega_{\mathcal{T}_E} )}^2
\leq
C_{\operatorname{stab}}
\sum_{E \in \mathcal{E} ( \mathcal{T} )}
\sum_{K \in \mathcal{T}_E }
\Vert
u_{\perp}
\Vert_{L^2 ( K )}^2
\\
&=
C_{\operatorname{stab}}
\sum_{K \in \mathcal{T} }
\sum_{E \in \mathcal{E} ( K )}
\Vert
u_{\perp}
\Vert_{L^2 ( K )}^2
\leq
3 C_{\operatorname{stab}}
\sum_{K \in \mathcal{T} }
\Vert
u_{\perp}
\Vert_{L^2 ( K )}^2
=
3 C_{\operatorname{stab}}
\Vert u_{\perp} \Vert_{L^2 ( \Omega )}.
\end{align*}
Consequently, we set $C_1 := 3 C_{\operatorname{stab}}$.
\end{proof} 

\begin{figure}
\begin{center}
\includegraphics[width = .45 \textwidth]{"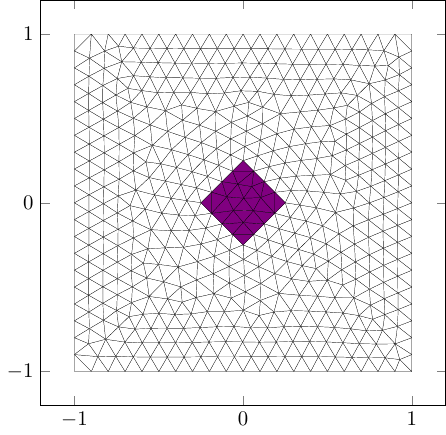"}
\hfill
\includegraphics[width = .45 \textwidth]{"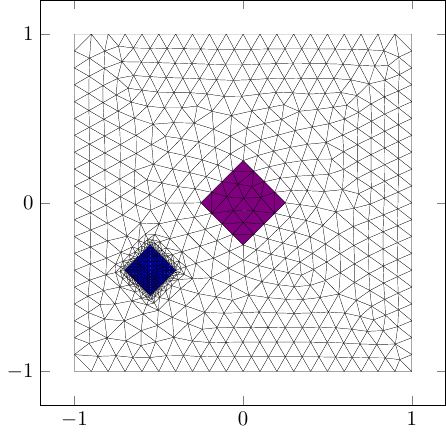"}
\end{center}
\caption{\textbf{Left:} The quasi-uniform mesh $\mathcal{T}_{\operatorname{qu}}$ with mesh size $h = 0.1$ before uniform refinement with the region $D$ marked in purple. \textbf{Right:} Initial mesh $\mathcal{T}_{\operatorname{lr}}$ with mesh size $h = 0.1$ before a one time local refinement of the blue region. The region $D$ is marked in purple.}
\label{Fig:Meshes}
\end{figure}

\begin{remark}
Since we can determine $C_1, C_2 >0$ explicitly, we see that $\kappa \leq C_1 C_2 = 9 C_{\operatorname{stab}} = O (k^8)$. Thus, we conclude that $q_{\max} = O ( 1 - k^{-4})$, which deteriorates for large polynomial degrees $k$.
\end{remark}

\section{Numerical experiments}
\label{Sec:NumericalExperiments}

In this section we illustrate the exponential decay of the $L^2$ orthogonal projection of locally supported source functions onto $\CR_k ( \mathcal{T} )$ away from the support of the source by numerical experiments. We first describe the general set-up of the experiments.  

Set $\Omega := ]-1,1[^2$ and let $D \subseteq \Omega$ be given by $D := \{\mathbf{x} \in \Omega \; \vert \; \vert x_1 \vert + \vert x_2 \vert \leq 1/4 \}$. For our experiments, we consider the locally supported source function $u_D := \mathbbm{1}_D/ \vert D \vert^{1/2}$. See Figure \ref{Fig:Meshes} for an illustration of $\Omega$ and $D$. By construction we have $\Vert u_D \Vert_{L^2 ( \Omega)} = 1$. We only consider meshes $\mathcal{T}$ that resolve the boundary of the region $D$ exactly. We set $\mathcal{D} := \{ K \in \mathcal{T} \; \vert \; K \subseteq D \}$. Following the notation convention introduced in Section \ref{SubSec:ProofDecay}, set $\mathcal{D}^{\ell}  := \{ K \in \mathcal{T} \; \vert \; \delta_{\CR}(K, \mathcal{D} ) \leq \ell \}$ and set $\omega_{\ell} := \bigcup_{K \in \mathcal{T} \setminus \mathcal{D}^{\ell -1 } } K$ for all $\ell \in \mathbb{N}_0$ with the convention that $\mathcal{D}^{-1} ( \mathcal{T} ) = \emptyset$.We plot $\Vert \Pi_{\CR,k}^{L^2} u_D \Vert_{L^2 ( \omega_{\ell} )}$ against $\delta_{\CR} ( D, \omega_{\ell}) = \ell$. Note that the distance relation holds by construction. We will test two cases. First, we consider a quasi-uniform mesh. We present the results in Section \ref{SubSec:QuasiUniform} and confirm that the exponential decay presented in Theorem \ref{Thm:Main2} can be observed in practice. Second, we consider a locally refined mesh in Section \ref{SubSec:LocallyRefined}. The goal here is to underline the fact that the discrete graph distance $\delta_{\CR}$ is indeed the right distance/decay measure. We will consider the polynomial degrees $k \in \{3,5,7,9,11,13,15,17\}$. The experiment data can be found in \cite{Git-NonLocality}.

\subsection{Quasi-uniform mesh}
\label{SubSec:QuasiUniform}
\begin{figure}
\includegraphics[width = .49 \textwidth]{"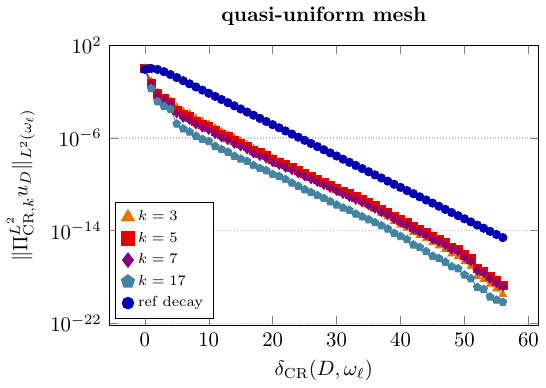"}
\hfill
\includegraphics[width = .49 \textwidth]{"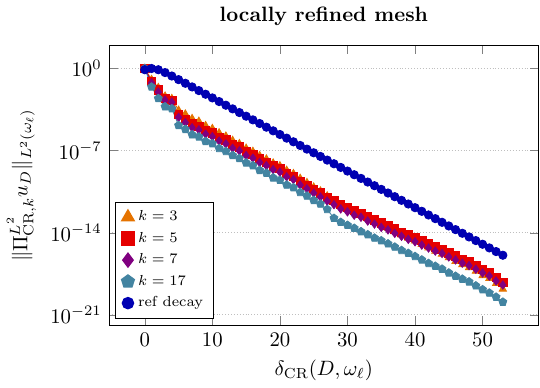"}
\caption{Decay of the $L^2$ norm of $\Pi_{\CR,k}^{L^2} u_D$ away from the source region $D$ on the quasi uniform mesh $\widehat{\mathcal{T}}_{\operatorname{qu}}$ (left) and on the locally refined mesh $\widehat{\mathcal{T}}_{\operatorname{lr}}$ (right). 
}
\label{Fig:Decay}
\end{figure}

Let $\mathcal{T}_{\operatorname{qu}}$ be the quasi-uniform mesh with mesh size $h = 0.1$, shown in Figure \ref{Fig:Meshes} (left), that resolves the boundary of $D$ exactly. Then let $\widehat{\mathcal{T}}_{\operatorname{qu}}$ be a uniform refinement of $\mathcal{T}_{\operatorname{qu}}$ using newest vertex bisection. 
In order to not overcrowd Figure \ref{Fig:Meshes}, we display $\mathcal{T}_{\operatorname{qu}}$. In Figure \ref{Fig:Decay}, we see the exponential decay for the polynomial degrees $k \in \{3,5,7,17\}$ We omit the other polynomial degrees as the figure would be too crowded but the other decays are qualitatively the same. On the left of Figure \ref{Fig:Rates} we see that the computed decay rates $q$ seem to be independent of the polynomial degree $k$ and the average decay rate $q_{\operatorname{av}} \approx 0.536$, which generates the blue reference decay for the quasi-uniform mesh in Figure \ref{Fig:Decay}. This is in stark contrast to the proven theoretic maximal decay rate $q_{\max} = O ( 1- k^{-4})$, indicating that the theoretical estimates are not sharp.

\subsection{Locally refined mesh}
\label{SubSec:LocallyRefined}
Let $\mathcal{T}_{\operatorname{lr}}$ be the mesh shown in on the right of Figure \ref{Fig:Meshes}. Note that $\mathcal{T}_{\operatorname{lr}}$ exactly resolves the border of the blue and purple regions. We then create $\widehat{\mathcal{T}}_{\operatorname{lr}}$ by marking the blue triangles for uniform refinement by newest vertex bisection. We repeat the same experiment as described above and observe very similar results as for the quasi-uniform mesh, see Figure \ref{Fig:Decay} (right) for reference. As before the the computed decay rates seem to be independent of the polynomial degree.

\appendix
\section{Technical results}

\begin{figure}
\centering
\includegraphics[scale = .9]{"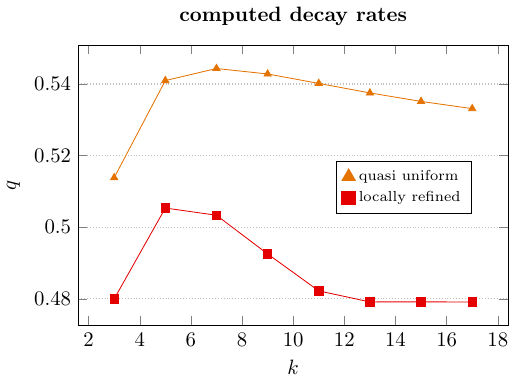"}
\caption{Computed decay rates for both experiments.}
\label{Fig:Rates}
\end{figure}
\begin{lemma}\label{A:Lem:JacobiIntegrals}
For all $i,j \in \mathbb{N}_0$ the following equality holds
\begin{align}
\int_{-1}^1
P_i^{(1,1)}(t)
P_j^{(1,1)}(t)
\operatorname{d} t
= 
\frac{2 (i+1)}{j+2}
\left(1 + (-1)^{(i+j)} \right)
=
\begin{cases}
\frac{4 (i+1)}{j+2}
& \text{ if } j+i \text{ is even},
\\
0
& \text{ if } j+i \text{ is odd}.
\end{cases}
\end{align}
\end{lemma}

\begin{proof}
Without loss of generality, we assume $i \leq j$. The proof is simply exploiting the derivative relation of Jacobi polynomials \cite[18.9.15]{NIST:DLMF}, integration by parts and the evaluation at $x = \pm 1$ (see, e.g.,\cite[Table 18.6.1]{NIST:DLMF}) and thus further details are omitted.
\end{proof}

\begin{lemma} \label{A:Lem:Functonal estimate}
For every $E \in \mathcal{E} ( \mathcal{T} )$, $j \in \range{k-1}$ and $u_{\CR} \in \CR_k ( \mathcal{T} )$, we have
\begin{align}
\vert F_{E,j} ( u_{\CR} ) \vert^2
& \leq
\frac{(k+2)(k+1)^3(4+k(k+1))}{2 \vert K \vert}
\Vert u_{\CR} \Vert_{L^2 ( K )}^2
\qquad
\forall K \in \mathcal{T}_E.
\label{A:Eq:Functional estimate}
\end{align}
\end{lemma}

\begin{proof}
From \cite[(4.4) \& (4.5)]{BS26-dRelCR}, we we estimate 
\begin{align}
\vert F_{E,j} ( u_{\CR} ) \vert^2
& \leq
\Vert g_{E,j} \Vert_{L^2 ( E )}^2 
\Vert u_{\CR} \Vert_{L^2 ( E )}^2,
\label{A:Eq:First functional estimate}
\end{align}
with $g_{E,j} 
:=
2 \gamma_j ( P_j^{(1,1)} ( 2 \varphi_{\mathbf{z}_0,E}^1 -1 )- c_j P_{k-1}^{(1,1)} ( 2 \varphi_{\mathbf{z}_0,E}^1 -1 )  )/ \vert E \vert \in \mathbb{P}_{k-1} ( E )
$ where the constants $\gamma_j, c_j \in \mathbb{R}$ are given by $\gamma_j := (2j + 3) ( j +2 )/(8 j + 8)$, $c_j := (1 + (-1)^j) (k+1)/(2j + 4)$ for $j \in \range{k-2}$ and $c_{k-1} := 1/(2k+1)$. An application of the discrete trace inequality, see, e.g., \cite[(12.12)]{ErnGuermondI}, reveals
\begin{align}
\Vert u_{\CR} \Vert_{L^2 ( E )}^2
& \leq
\frac{(k+1)(k+2)}{2}
\frac{\vert E \vert}{\vert K \vert}
\Vert u_{\CR} \Vert_{L^2 ( K )}^2
\qquad 
\forall K \in \mathcal{T}_E.
\label{A:Eq:Discrete trace ineq}
\end{align}
We now consider $\Vert g_{E,j} \Vert_{L^2 ( E )}^2$. An affine pullback to the interval $[-1,1]$, and multiplying out the square yields
\begin{align*}
\Vert g_{E,j} \Vert_{L^2 ( E )}^2 
&=
\frac{\vert E \vert}{2}
\int_{-1}^1
\frac{4 \gamma_j^2}{\vert E \vert^2}
\left(
P_j^{(1,1)}(t)^2 
+ 
c_j^2 
P_{k-1}^{(1,1)}(t)^2
-
2 c_j 
P_j^{(1,1)}(t)
P_{k-1}^{(1,1)}(t)\right)
\operatorname{d}t.
\end{align*}
Since $c_j \geq 0$, \eqref{A:Lem:JacobiIntegrals} gives the lower bound $2 c_j \int_{-1}^1 P_j^{(1,1)}(t) P_{k-1}^{(1,1)}(t) \operatorname{d}t \geq 0$. Hence we obtain
\begin{align}
\Vert g_{E,j} \Vert_{L^2 ( E )}^2 
&
\leq
\frac{2 \gamma_j^2}{\vert E \vert}
\left(
\frac{4(j+1)}{j+2}
+
c_j^2
\frac{4 k}{k+1}\right).
\label{A:Eq:Estimate moment function norm}
\end{align}
It is easy to see, that $c_j \leq (k+1)/2$ as well as $1/2 \leq(j+1)/ (j+2) \leq 1$ for all $j \in \range{k-1}$.Since $(2j+3)/(8j+8) \leq 1$ for all $j \in\range{k-1}$, we conclude that $\gamma_j \leq k+1$. Plugging these three estimates into \eqref{A:Eq:Estimate moment function norm} gives
\begin{align}
\Vert g_{E,j} \Vert_{L^2 ( E )}^2
& \leq
\frac{(k+1)^2 (4+k (k+1))}{\vert E \vert}.
\label{A:Eq:Estimate moment function norm final}
\end{align}
Thus combing \eqref{A:Eq:Discrete trace ineq} and \eqref{A:Eq:Estimate moment function norm final} into \eqref{A:Eq:First functional estimate} concludes the proof.
\end{proof}

\begin{lemma} \label{A:Lem:L2basis function norm estimate}
For any $E \in \mathcal{E} ( \mathcal{T} )$ and $j \in \range{k-1}$, $\Vert b_{E,j}^{L^2} \Vert_{L^2 ( K )} \leq 2/3 \vert K \vert$ for all $K \in \mathcal{T}$ holds. 
\end{lemma}

\begin{proof}
Let $(E,j) \in \mathcal{E}( \mathcal{T} ) \times \range{k-1}$ and $K \in \mathcal{T}_E$ be arbitrarily chosen but fixed. By construction of $b_{E,j}^{L^2}$ in \eqref{Eq:Def edge functions SkE perp}, we have that
\begin{align*}
\Vert b_{E,j}^{L^2} \Vert_{L^2 ( \Omega )}^2
=&
\Vert b_{E,j} \Vert_{L^2 ( K )}^2
-
\Vert \Pi_{S,k}^{L^2}  b_{E,j} \Vert_{L^2 ( \Omega )}^2
\leq
\Vert b_{E,j} \Vert_{L^2 ( \Omega )}^2,
\end{align*}
since $\Pi_{S,k}^{L^2}$ is the $L^2$ orthogonal projection onto $S_{k,0}^{\mathcal{E}} ( \mathcal{T} )$.
We consider any $K \in \mathcal{T}_E$ and we first assume that $j = k-1$. Then \cite[(4.2a)]{BS26-dRelCR} and an affine pullback to the reference element $T$ reveals
\begin{align*}
\Vert b_{E,k-1} \Vert_{L^2 ( K )}^2
&=
\frac{\vert K \vert}{\vert T \vert}
\int_{0}^1
\int_{0}^{1-y}
P_k^{(0,0)} (1-2x)^2
\operatorname{d}y
\operatorname{d}x
=
\frac{\vert K \vert}{\vert T \vert}
\int_0^1
\overbrace{(1-y)}^{\geq 0} 
P_k^{(0,0)} (1-2x)^2
\operatorname{d}x
\\
&\leq
\frac{\vert K \vert}{\vert T \vert}
\int_{0}^1
P_k^{(0,0)} (1-2x)^2
\operatorname{d}x.
\end{align*}
Another affine pullback to the interval $[-1,1]$ and an application of \cite[7.391(1.)]{GradshteynRyzhik-Table-8th} with $\alpha = \beta = 0$ gives $\Vert b_{E,k-1} \Vert_{L^2 ( K )}^2 \leq 2 \vert K \vert/(2k+1)$ since $\vert T \vert = 1/2$. We now assume that $j \in \range{k-2}$. Similarly as before, using \cite[(4.2b)]{BS26-dRelCR}, we compute
\begin{align*}
\Vert b_{E,j} \Vert_{L^2 ( K )}^2
=
2 \vert K \vert
\int_0^1 \int_0^{1-y}
y^2 (1 -y -x)^2 
P_j^{(1,1)} (1-2y)^2 
\operatorname{d}x
\operatorname{d}y.
\end{align*}
Some elementary computations reveal $\int_0^{1-y} (1-y-x)^2 \operatorname{d}x = (1-y)^3/3$. Again, since $0\leq 1-y \leq 1$ and $0 \leq y \leq 1$ for all $y \in [0,1]$, we conclude that $y^2 (1-y)^3 \leq y(1-y)$ for all $y \in [0,1]$. This, an affine pull back to the interval $[-1,1]$ and an application of \cite[7.391(1.)]{GradshteynRyzhik-Table-8th} with $\alpha = \beta = 1$ implies
\begin{align*}
\Vert b_{E,j} \Vert_{L^( K )}^2
&\leq
2 \vert K \vert
\frac{1}{2^3}
\frac{2^3 (j + 1)! (j+1)!}{j!(j+2)!(2j+3)}
=
2\vert K \vert
\frac{j+1}{(j+2)(2j+3)}
\leq
\frac{2}{3}\vert K \vert. 
\qedhere
\end{align*}
\end{proof}

\printbibliography
\end{document}